\documentclass[11pt,a4paper,reqno]{amsart}
\usepackage[T1]{fontenc}
\usepackage{lmodern,amssymb,esint,microtype}
\usepackage{tikz}

\AtBeginDocument{\begingroup\footnotesize\fontencoding{OT1}\selectfont\endgroup}

\usepackage[margin=30mm,footskip=24pt]{geometry}
\usepackage[hidelinks,bookmarksnumbered]{hyperref}
\hypersetup{
  pdftitle={Sharp bounds for the nodal and singular sets of Dirichlet eigenfunctions of the planar p-Laplacian},
  pdfauthor={Hairong Liu, Lekai Wang, Xiaoping Yang},
  pdfsubject={Nonlinear spectral geometry},
  pdfkeywords={p-Laplacian, Dirichlet eigenfunctions, nodal set, singular set}
}

\numberwithin{equation}{section}
\newtheorem{theorem}{Theorem}[section]
\newtheorem{proposition}[theorem]{Proposition}
\newtheorem{lemma}[theorem]{Lemma}
\newtheorem{corollary}[theorem]{Corollary}
\theoremstyle{remark}
\newtheorem*{remark}{Remark}
\renewcommand{\Re}{\operatorname{Re}}
\renewcommand{\Im}{\operatorname{Im}}
\newcommand{\R}{\mathbb R}
\newcommand{\C}{\mathbb C}
\newcommand{\Hp}{\mathbb H}
\newcommand{\HH}{\mathcal H}
\newcommand{\ZZ}{\mathbb Z}
\newcommand{\ii}{\mathrm i}
\newcommand{\db}{\partial_{\bar z}}
\newcommand{\dz}{\partial_z}
\newcommand{\dd}{\,\mathrm d}
\newcommand{\loc}{\mathrm{loc}}
\newcommand{\Div}{\operatorname{div}}
\newcommand{\dist}{\operatorname{dist}}
\newcommand{\osc}{\operatorname{osc}}
\newcommand{\Lip}{\operatorname{Lip}}
\newcommand{\diam}{\operatorname{diam}}
\newcommand{\sign}{\operatorname{sgn}}
\newcommand{\tr}{\operatorname{Tr}}
\newcommand{\one}{\mathbf 1}
\newcommand{\B}{\mathcal B}
\newcommand{\LL}{\mathcal L}
\newcommand{\M}{\mathsf M}
\newcommand{\W}{\mathcal W}
\newcommand{\T}{\mathcal T}
\newcommand{\A}{\mathcal A}

\title[Sharp bounds for nodal and singular sets]
{Sharp bounds on nodal and singular sets of
Dirichlet $p$-Laplacian eigenfunctions in planar domains}

\author{Hairong Liu, Lekai Wang, Xiaoping Yang}

\address[Hairong Liu]{School of Mathematics and Statistics,
  Nanjing University of Science and Technology, Nanjing 210094, P.R. China}
\email{\href{mailto:hrliu@njust.edu.cn}{hrliu@njust.edu.cn}}

\address[Lekai Wang]{School of Mathematics, Nanjing University,
  Nanjing 210093, P.R. China}
\email{\href{mailto:lkwang@smail.nju.edu.cn}{lkwang@smail.nju.edu.cn}}

\address[Xiaoping Yang]{School of Mathematics, Nanjing University,
  Nanjing 210093, P.R. China}
\email{\href{mailto:xpyang@nju.edu.cn}{xpyang@nju.edu.cn}}



\begin{document}

\begin{abstract}
Let $1<p<\infty$ and let $(\lambda,u)$ be a Dirichlet eigenpair
of the $p$-Laplacian on a bounded planar domain $\Omega$.
If $\Omega$ is Lipschitz, we prove that the interior nodal set
of $u$ has length at most $C(\Omega,p)\lambda^{1/p}$.
Without any regularity assumption on $\partial\Omega$, the number
of singular zeros satisfies
\[
 \#\{x\in\Omega:u(x)=0,\ \nabla u(x)=0\}
 \le \max\{\mathcal N(u)-2,0\}
 \le \frac{1}{\pi}|\Omega|\lambda^{2/p},
\]
where $\mathcal N(u)$ denotes the number of nodal domains of $u$.
Here $1/\pi$ is the best constant independent of $p$.
Both powers of $\lambda$ are sharp on the unit square.
The linear dependence on $|\Omega|$ is optimal at fixed $\lambda$.
\end{abstract}

\maketitle

\section{Introduction and main results}\label{sec:introduction}

Yau~\cite{Yau} conjectured that on a closed connected Riemannian
manifold of dimension $n\ge2$, the nodal set $Z_v=\{v=0\}$ of a real
Laplace eigenfunction $v$ with eigenvalue $\lambda>0$ satisfies
\[
 c\sqrt{\lambda}\le\mathcal{H}^{n-1}(Z_v)\le C\sqrt{\lambda}.
\]
Here $\mathcal{H}^d$ denotes $d$-dimensional Hausdorff measure, and
$c,C>0$ depend only on the manifold and metric. Donnelly and
Fefferman~\cite{DF} proved both bounds for real analytic metrics.
For smooth metrics, Logunov proved the lower bound~\cite{LogLower}
and a polynomial upper bound in dimensions $n\ge3$~\cite{LogUpper}.
The conjectured upper bound fails for some smooth metrics in dimensions
three and four~\cite[Theorems~1.1 and~1.2]{SmoothCounterexamples}.
For upper bounds on smooth surfaces, see~\cite{Dong,DFSurface,LM}
and the sharp bound in~\cite{SharpSurface}.
For Dirichlet Laplace eigenfunctions $v$ on a bounded $C^1$ domain
$D\subset\mathbb{R}^n$, $n\ge2$, Logunov, Malinnikova, Nadirashvili
and Nazarov~\cite{LMNN} proved
\[
 \mathcal{H}^{n-1}(Z_v\cap D)\le C_D\sqrt{\lambda}.
\]
In the plane this matches the lower bound of Br\"uning and
Gromes~\cite{BG} for large $\lambda$. The upper bound was known
for analytic boundaries~\cite{DFBoundary} and extends to quasiconvex
Lipschitz domains~\cite{ZZ} and Lipschitz polytopes~\cite{CZ}.

Hardt and Simon~\cite{HS} proved that $Z_v$ has locally finite
$(n-1)$-dimensional measure for nontrivial solutions $v$ of
second-order uniformly elliptic equations in divergence form with
symmetric Lipschitz leading coefficients and bounded lower-order
coefficients. Naber and Valtorta~\cite{NV} obtained a local $O(r^2)$
volume bound for the $r$-neighborhood of the singular set. In the
plane, Zhu~\cite{ZhuPlane} bounded the number of singular points in a
disk by a linear function of the doubling index on a larger disk.
See also~\cite{Cheng,HHL} for further local results on nodal and
singular sets.

For $1<p<\infty$, the first Dirichlet eigenvalue of the $p$-Laplacian
on a smooth bounded connected domain is simple and isolated~\cite{Anane}.
First eigenfunctions have a fixed sign~\cite{KL}, and second
eigenfunctions have exactly two nodal domains~\cite{CFG}.
See also~\cite{ADS,DR} on symmetry and nodal domains.
On bounded planar domains, Poliquin~\cite[Theorem~2.5 of the preprint]{Poliquin}
states a nodal length lower bound of order $\lambda^{1/p}$ for large
$\lambda$. For planar $p$-Laplacian eigenfunctions,
Mercuri~\cite{MercuriI,MercuriII} proved unique continuation,
finite vanishing order at every interior zero and isolation of each
singular zero in the critical set.

Local isolation alone does not rule out accumulation at the boundary.
Let $\Omega\subset\mathbb R^2$ be a bounded connected open set and
$1<p<\infty$. We consider
\begin{equation}\label{eq:eigen}
 \begin{cases}
  -\Delta_p u=-\operatorname{div}(|\nabla u|^{p-2}\nabla u)
    =\lambda |u|^{p-2}u & \text{in }\Omega,\\[3pt]
  u=0 & \text{on }\partial\Omega.
 \end{cases}
\end{equation}
An eigenfunction is a real weak solution $u\in W^{1,p}_0(\Omega)\backslash\{0\}$ of \eqref{eq:eigen} satisfying
\[
 \int_\Omega |\nabla u|^{p-2}\nabla u\cdot\nabla\varphi
 =\lambda\int_\Omega |u|^{p-2}u\varphi
 \qquad\text{for all }\varphi\in W^{1,p}_0(\Omega),
\]
where $W^{1,p}_0(\Omega)$ is the closure of $C_c^\infty(\Omega)$ in
$W^{1,p}(\Omega)$. Testing with $u$ yields
$\lambda^{1/p}\ge\lambda_{1,p}(\Omega)^{1/p}>0$, where
$\lambda_{1,p}(\Omega)$ denotes the first Dirichlet eigenvalue.

By Lemma~\ref{lem:local}(3) with $K=\lambda^{1/p}$ and $M_f=0$,
we have $u\in C^1_{\loc}(\Omega)$. Set
\[
 Z_u=\{x\in\Omega:u(x)=0\},\qquad
 \Sigma_u=\{x\in Z_u:\nabla u(x)=0\}.
\]
Let $\mathcal N(u)$ be the number of components of $\Omega\setminus Z_u$.
We write $\operatorname{ind}_z(\nabla u)$ for the Poincar\'e--Hopf
index of $\nabla u$ at an isolated zero $z$. 

\begin{theorem}\label{thm:length}
Let $\Omega\subset\mathbb R^2$ be a bounded connected Lipschitz domain
and let $1<p<\infty$. There exists a constant $C=C(\Omega,p)>0$ such
that every eigenpair $(\lambda,u)$ of~\eqref{eq:eigen} satisfies
\[
 \mathcal H^1(Z_u)\le C\lambda^{1/p}.
\]
The exponent $1/p$ is optimal.
\end{theorem}

To our knowledge, for $p\ne2$ no global upper bound for the nodal
length in terms of $\Omega$, $p$ and $\lambda$ was previously
available, even on smooth bounded planar domains.

\begin{theorem}\label{thm:singular}
Let $1<p<\infty$ and let $(\lambda,u)$ be an eigenpair of~\eqref{eq:eigen}
on a bounded connected open set $\Omega\subset\mathbb R^2$. Each
$z\in\Sigma_u$ is an isolated zero of $\nabla u$, 
$d_z:=-\operatorname{ind}_z(\nabla u)\ge1$, and
\[
 \#\Sigma_u\le\sum_{z\in\Sigma_u}d_z
 \le\max\{\mathcal N(u)-2,0\}
 \le\frac{|\Omega|\lambda^{2/p}}{\pi\lambda_{1,p}(B_1)^{2/p}}.
\]
The coefficient and the powers of $|\Omega|$ and $\lambda$ are optimal.
\end{theorem}

Here $B_1$ is the unit disk. By the proof of Lemma~\ref{lem:domain},
$\lambda_{1,p}(B_1)\ge1$. The best coefficient of
$|\Omega|\lambda^{2/p}$ independent of $p$ is $1/\pi$.

In Section~\ref{sec:local} we add to the complex gradient a term that
vanishes on $Z_u$. A holomorphic factor $F$ gives a local unit vector
field $n_F$ with $n_F\cdot\nabla u\ge c|\nabla u|$ on $Z_u\setminus\Sigma_u$,
where $c>0$. Integration by parts gives the local length bound in
Proposition~\ref{prop:terminal}.

In Section~\ref{sec:singular} we fix a finite nonempty set
$S\subseteq\Sigma_u$. Each sector at $z\in S$ gives one edge from $z$
to its nodal domain. Since the signs alternate, Euler's formula gives
\[
 \sum_{z\in S}\deg z=2\sum_{z\in S}(d_z+1)
 \le 2(\#S+\mathcal N(u))-4.
\]

In Section~\ref{sec:weighted} we bound the weighted mass on a disk near
the boundary by $CS_j^N$ times that on a surrounding annulus.
Since $\log(CS_j^N)/S_j\to0$ as $S_j\to\infty$, we can pass to the
logarithmic limit. Proposition~\ref{prop:profiles} shows that this limit
is subharmonic after even reflection in conformal coordinates.
We then sum the local bounds by subdivision as in~\cite{SharpSurface}.

For each integer $n\ge2$, odd reflection on $\Omega=(0,1)^2$
gives an eigenpair $(\lambda,u)$ with
\[
 \lambda=n^p\lambda_{1,p}(\Omega),\qquad
 \HH^1(Z_u)=2(n-1),\qquad
 \#\Sigma_u=(n-1)^2.
\]
For the sharp constant in Theorem~\ref{thm:singular}, we keep only
the inscribed disk and a thin strip along the sides of each square
(Section~\ref{sec:examples}).

\section{Local estimates and the complex gradient}\label{sec:local}

\subsection{Interior estimates and boundary decay}
For $\alpha>0$ write $s^{[\alpha]}=|s|^{\alpha-1}s$.
We consider the local equation
\begin{equation}\label{eq:eig-loc}
 -\Delta_p U=K^p U^{[p-1]},\qquad K\ge0.
\end{equation}
For $U(X)=u(x_0+\ell X)$ we have $K=\lambda^{1/p}\ell$, also after rotation.

\begin{lemma}\label{lem:local}
Let $G\subset\R^2$ be an open set, $B_r=B_r(X_0)$, and $K,M_f\ge0$ with $Kr\le1$.
Suppose $U\in W^{1,p}(B_r\cap G)$ solves $-\Delta_p U=f$ weakly in $B_r\cap G$ with
\[
 |f|\le K^p|U|^{p-1}+M_f \quad\text{a.e.\ in }B_r\cap G,
\]
and $\eta U\in W^{1,p}_0(B_r\cap G)$ for every $\eta\in C_c^\infty(B_r)$.
Extend $U$ by zero outside $G$. Then there exist $C=C(p)>0$ and $\beta=\beta(p)\in(0,1)$ such that:
\begin{enumerate}
\item We have
\[
 \|U\|_{L^\infty(B_{r/2})}\le C\left[
 \left(\fint_{B_r}|U|^p\right)^{1/p}+(r^pM_f)^{1/(p-1)}\right].
\]
\item If $r=1$, $X_0\in\partial G$ and a unit segment from $X_0$
lies in $\R^2\setminus G$, then
\begin{equation}\label{dec}
 |U(X)|\le CM_*|X-X_0|^\beta\quad\text{a.e.\ in }B_{1/2},\qquad
 M_*=\|U\|_{L^\infty(B_1)}+M_f^{1/(p-1)} .
\end{equation}
\item If $B_r\subset G$, then $U\in C^1_{\loc}(B_r)$, $|\nabla U|^{p-2}\nabla U\in W^{1,2}_{\loc}(B_r)$, and
\[
 r\|\nabla U\|_{L^\infty(B_{r/2})}\le C\left[
 \left(\fint_{B_r}|U|^p\right)^{1/p}+(r^pM_f)^{1/(p-1)}\right].
\]
\end{enumerate}
\end{lemma}

\begin{proof}
Scale to $B_1(0)$, replacing $(K,M_f)$ by $(Kr,r^pM_f)$.

\emph{Local boundedness.}
Extend $f$ by zero. For $0\le\eta\in C_c^\infty(B_1)$ the cutoff
hypothesis allows the test $\eta T_\varepsilon(U)$, where
$T_\varepsilon(t)=t/\max\{\varepsilon,|t|\}$. Since $T_\varepsilon'\ge0$,
letting $\varepsilon\downarrow0$ gives, with $p'=p/(p-1)$,
\[
 -\Delta_p|U|\le |f|\ \text{in }B_1,\qquad
 \|f\|_{p'}^{1/(p-1)}\le C A,\qquad A=\|U\|_p+M_f^{1/(p-1)} .
\]
For $1<p<2$ apply \cite[Theorem~1.3, p.~3]{Goering} to this subsolution
with radii $1/2,3/4$, Euclidean norm, $\gamma=p$ and zero vector
datum. The data exponent $(p')^2>2/(p-1)$ requires precisely
$|f|\in L^{p'}$. For $p=2$ use \cite[Theorem~8.17, p.~194]{GT}
with data exponent $4$. For $p>2$, testing with $\eta^p U$ for a
fixed cutoff equal to one on $B_{1/2}$ and using Morrey's inequality gives
\[
 \|U\|_{L^\infty(B_{1/2})}\le C\|\nabla(\eta U)\|_p\le CA .
\]

\emph{Boundary decay.}
Assume $0<M_*<\infty$. Cut $B_1$ along the excluded segment $E$.
For $s\le1/2$,
\[
 \operatorname{cap}_p(E\cap\overline B_s,B_{2s})
 \ge c_p s^{2-p}=c'_p\operatorname{cap}_p(\overline B_s,B_{2s}).
\]
Indeed, scale the slit to $[0,1]\times\{0\}$. For each admissible
$\varphi\in C_c^\infty(B_2)$, integration on vertical lines gives
$1\le 2^{1/p'}\|\nabla\varphi\|_p$.

Take $0\le\eta\in C_c^\infty(B_1)$ equal to one on $B_{1/2}$.
Then $\eta|U|\in W^{1,p}_0(B_1\setminus E)$. For
$M(s)=\|U\|_{L^\infty(B_s)}$, Hara's contraction
\cite[Lemma~4.4, p.~536]{Hara} with weight one gives
$M(\theta s)\le M(s)/4$ if $s^p\|f\|_\infty\le c_p M(s)^{p-1}$.
Otherwise $M(s)\le Cs^{p'}M_*$. Thus for a fixed $0<\theta<1$,
\[
 M(\theta s)\le\tfrac14 M(s)+Cs^{p'}M_* .
\]
Iteration with $\theta^\beta>1/4$ proves \eqref{dec}.

\emph{Interior estimates.}
Applying (1) on smaller disks gives $|U|+|f|^{1/(p-1)}\le CA$
on $B_{3/4}$. By homogeneity, apply
\cite[preprint, Proposition~1, p.~2]{LL} on $B_{1/4}(X)$,
$X\in B_{1/2}$. The regularity of the flux follows from
\cite[preprint, Theorem~1.1, p.~2]{ACF} with the Euclidean norm
since $f\in L^2_{\loc}$.
\end{proof}

\begin{remark}
For Dirichlet eigenfunctions on any bounded open $\Omega\subset\R^2$,
(1) with $r=\lambda^{-1/p}$ gives
$\|u\|_{L^\infty(\Omega)}\le C_p\lambda^{2/p^2}\|u\|_{L^p(\Omega)}$.
By \cite[preprint, Proposition~1, p.~2]{LL}, solutions of
$-\Delta_p U=f$ with $U,f$ locally uniformly bounded are
precompact in $C^1_{\loc}$.
\end{remark}

\subsection{The complex gradient and the Beltrami equation}
Identify $X$ with $z=X_1+\ii X_2$, set
$2\dz=\partial_{X_1}-\ii\partial_{X_2}$,
$2\db=\partial_{X_1}+\ii\partial_{X_2}$. For measurable complex coefficients $\mu, \nu$, define the Beltrami operator $\LL_{\mu,\nu}w=\db w-\mu\dz w-\nu\overline{\dz w}$.

\begin{lemma}\label{lem:bel}
Let $G \subset \mathbb{R}^2$ be an open set, and suppose $U \in W^{1,p}_{\mathrm{loc}}(G)$ solves $-\Delta_p U = f$ weakly in $G$ with $f \in L^\infty_{\mathrm{loc}}(G)$. Set $m=\max\{1, p-1\}$ and
$H=|\nabla U|^{m-1}(U_{X_1}-\ii U_{X_2})$. We set $\vartheta = \arg\nabla U$ on $\{|\nabla U| > 0\}$ and
\[
 \mu=\frac{2-p}{2p}e^{2\ii\vartheta},\qquad
 \nu=\frac{|p-2|}{2p}e^{-2\ii\vartheta},
\]
and we set $\mu=\nu=0$ on $\{\nabla U = 0\}$. Then $H\in C(G)\cap W^{1,2}_{\loc}(G)$ and
\begin{equation}\label{bel}
 \LL_{\mu, \nu} H=-\frac{m}{m+p-1}\one_{\{|\nabla U| > 0\}}|\nabla U|^{m-p+1}f\quad\text{a.e.}
\end{equation}
\end{lemma}

\begin{proof}
By Lemma~\ref{lem:local}(3), $\mathbf a=|\nabla U|^{p-2}\nabla U$ is continuous
and locally $W^{1,2}$. So is $\bar H=|\mathbf a|^{m/(p-1)-1}\mathbf a$
by local Lipschitz continuity in $\mathbf a$. On $\{|\nabla U|=0\}$ both
derivatives vanish a.e., hence so does $f$. Elsewhere $\log|\nabla U|$ and
local arguments of $\mathbf a$ are locally $W^{1,2}$.
For $n=\nabla U/|\nabla U|$, $Jn=(-n_2,n_1)$, the curl and divergence equations give
\[
 \partial_n\vartheta=\partial_{Jn}\log|\nabla U|,\qquad
 (p-1)\partial_n\log|\nabla U|+\partial_{Jn}\vartheta=-|\nabla U|^{1-p}f .
\]
Put $A=\partial_n\log|\nabla U|$, $B=\partial_{Jn}\log|\nabla U|$, $D=e^{2\ii\vartheta}\dz H$.
Differentiating $H=|\nabla U|^m e^{-\ii\vartheta}$ gives
\begin{align*}
 2|\nabla U|^{-m}D&=(m+p-1)A-\ii(m+1)B+|\nabla U|^{1-p}f,\\
 2|\nabla U|^{-m}\db H&=(m-p+1)A+\ii(m-1)B-|\nabla U|^{1-p}f .
\end{align*}
Since $m=\max\{1,p-1\}$,
$\mu\dz H+\nu\overline{\dz H}
=\frac{m-p+1}{m+p-1}\Re D-\ii\frac{m-1}{m+1}\Im D$.
Subtracting cancels $A,B$ and proves \eqref{bel}.
\end{proof}

In Lemmas~\ref{lem:right}--\ref{lem:wallfactor} we use the band
\[
 \mathcal U=\mathcal U_\gamma(I,d)
 :=\{(x,y):x\in I,\ \gamma(x)<y<\gamma(x)+d\},
\]
where $I\subset\R$ is an open interval, $d>0$ and
$\gamma:\R\to\R$ is Lipschitz.

\begin{lemma}\label{lem:right}
Suppose $\mu,\nu$ are measurable complex functions on $\mathcal U$
with $|\mu|+|\nu|\le k_0<1$ a.e. Then there exist $t>2$, $C>0$
and an $\R$-linear right inverse
\[
    \mathcal{R} : L^\infty(\mathcal{U};\mathbb{C}) \to L^\infty(\mathcal{U};\mathbb{C}) \cap W^{1,t}_{\mathrm{loc}}(\mathcal{U})
\]
of $\mathcal{L}_{\mu,\nu}$, i.e. $\mathcal{L}_{\mu,\nu}(\mathcal{R}f) = f$ in $\mathcal{U}$, such that for every $f \in L^\infty(\mathcal{U};\mathbb{C})$ and every disk $B_d$ of radius $d$,
\begin{equation}\label{right:bounds}
 \Vert{}\mathcal{R}f\Vert{}_{L^\infty(\mathcal{U})} \le C d\Vert{}f\Vert{}_{L^\infty(\mathcal{U})}, \qquad \Vert{}\nabla (\mathcal{R}f)\Vert{}_{L^t(B_d \cap \mathcal{U})} \le C d^{2/t} \Vert{}f\Vert{}_{L^\infty(\mathcal{U})}.
\end{equation}
Here $t>2$ and $C$ depend only on $k_0$.
\end{lemma}

\begin{proof}
\emph{Step~1. Extension.}
By scaling take $d=1$. The vertical translates of $\mathcal U$ by
integers tile $I\times\R$ up to null sets. Extend by
\[
 (\mu,\nu,f)(x,y+n)=(\mu,\nu,(-1)^n f)(x,y)
 \quad ((x,y)\in\mathcal U,\ n\in\ZZ)
\]
and by zero off $I\times\R$.

\emph{Step~2. Inversion in $L^2$.}
On $\Pi=\R\times(0,1)$ use $v(x,y+1)=-v(x,y)$. The Fourier symbols
of $\db,\dz$ are $(\ii\xi\mp(2n+1)\pi)/2$, of equal modulus at
least $\pi/2$. Thus $\db:W^{1,2}_{\rm anti}\to L^2_{\rm anti}$ is
invertible and $\dz\db^{-1}$ is isometric. Conjugation preserves
antiperiodicity, so
\begin{equation}\label{right:L2inv}
 \|I-\LL\db^{-1}\|_{2\to2}\le k_0,\qquad
 \|\LL^{-1}\|_{L^2_{\rm anti}\to W^{1,2}_{\rm anti}}\le C_*
\end{equation}
by the Neumann series, with $\LL=\LL_{\mu,\nu}$.

\emph{Step~3. Bounded data.}
For $\phi_a=e^{-c|x-a|}$ the product rule gives
\[
 \phi_a\LL(\phi_a^{-1}v)=\LL v-
 \frac{\phi_a'}{2\phi_a}\big((1-\mu)v-\nu\bar v\big).
\]
The perturbation has norm at most $c$. Take $cC_*<1/2$ and solve
at $a=0$ with datum $\phi_0 f\in L^2(\Pi)$, setting $w=\phi_0^{-1}v$.
Since $\phi_a/\phi_0\in W^{1,\infty}$ for each $a$, the same
estimate applies to $\phi_aw$. By antiperiodicity,
\[
 \|\phi_aw\|_{W^{1,2}(\Pi)}\le2C_*\|\phi_a f\|_2,\qquad
 \sup_z\|w\|_{W^{1,2}(B_2(z))}\le C\|f\|_\infty .
\]

\emph{Step~4. Local higher integrability.}
Let $\mathcal C h=(\pi z)^{-1}*h$, $\B=\dz\mathcal C$.
By \cite[Theorems~4.3.10 and~4.5.3]{AIM}, $\|\B\|_{2\to2}=1$
and $\B$ is bounded on $L^4$. Interpolate to choose $t>2$
with $k_0\|\B\|_{t\to t}<1$. For any $w\in W^{1,2}(B_2)$ solving
$\LL w=f$, take $\eta\in C_c^\infty(B_2)$ equal to one on $B_1$
with $|\nabla\eta|\le C$. Extend $u_0=\eta w$ and the coefficients by
zero. With $\T h=\mu\B h+\nu\overline{\B h}$,
\[
 (I-\T)\db u_0=\LL u_0,\qquad
 \|\nabla u_0\|_t\le C\|\LL u_0\|_t
 \le C(\|f\|_{L^t(B_2)}+\|w\|_{L^t(B_2)}).
\]
Indeed, the Neumann series agree on $L^2\cap L^t$ and
$|\LL u_0-\eta f|\le C|w||\nabla\eta|$.
For the solution in Step~3, Sobolev embedding bounds $\|w\|_{L^t(B_2)}$
and Morrey's inequality gives the uniform bound.
All operations are real-linear. For the rescaled data and coefficients
let $v$ be the unit-height solution. Then $w(z)=d\,v(z/d)$ gives
\eqref{right:bounds}.
\end{proof}

\begin{remark}
The solution $\mathcal R f$ extends across the graph $y=\gamma(x)$
with local $C^{0,1-2/t}$ bounds uniform in $I$ and $\gamma$.
\end{remark}

\subsection{Factorization of the modified complex gradient}
We retain $m,H,\mu,\nu$ from Lemma~\ref{lem:bel}.
The source in \eqref{bel} need not be bounded by a multiple of $|H|$.
Following Mercuri~\cite[Lemmas~2.3--2.4]{MercuriII}, we correct $H$
by a term vanishing wherever $U=0$. We need quantitative bounds on bands
and an error estimate for the boundary approximation.

\begin{lemma}\label{lem:corr}
Let $U\in W^{1,p}_{\loc}(\mathcal U)$ solve $-\Delta_p U=f$
weakly in $\mathcal U$ with $f\in L^\infty_{\loc}(\mathcal U)$.
For $K\ge0$, set
\[
 \varepsilon_f=\|f-K^p U^{[p-1]}\|_{L^\infty(\mathcal{U})},\qquad
 \delta=(Kd)^p+d\varepsilon_f.
\]
There exist constants $\tau_0, C > 0$ and $t > 2$, such that if $Kd,d\varepsilon_f\le\tau_0$, there are complex functions $v, \sigma \in L^\infty(\mathcal{U}) \cap W^{1,t}_{\mathrm{loc}}(\mathcal{U})$ for which $\W=H-v(U/d)^{[m]}$ satisfies
\begin{equation}\label{corr:eq}
 (\db-\mu_0\dz)(e^{-\sigma}\W)=e^{-\sigma}R_f,\qquad
 |R_f|\le C\varepsilon_f,\qquad |\mu_0|\le |p-2|/p,
\end{equation}
where $\mu_0 = \mu + \nu \overline{\partial_z \mathcal{W}}/\partial_z \mathcal{W}$, and
\[
 \Vert{}v\Vert{}_{L^\infty(\mathcal{U})} + \Vert{}\sigma\Vert{}_{L^\infty(\mathcal{U})} \le C\delta,
\]
\begin{equation}\label{corr:grad}
 \Vert{}\nabla v\Vert{}_{L^t(\mathcal{U} \cap B_d)} + \Vert{}\nabla \sigma\Vert{}_{L^t(\mathcal{U} \cap B_d)} \le C d^{2/t - 1}\delta
\end{equation}
for every disk $B_d$ of radius $d$. Here $C, \tau_0>0$, $t>2$ depend only on $p$.
\end{lemma}

\begin{proof}
Write $\LL H=f_0+r_f$, replacing $f$ by $K^p U^{[p-1]}$ in
\eqref{bel} to define $f_0$. Since $0\le m-p+1\le m$,
$|r_f|\le C\varepsilon_f(1+|H|)$. Hence
\[
 r_f=s_fH+R_f,\qquad R_f=\frac{r_f}{1+|H|^2},\quad
 s_f=\bar H R_f,\qquad |s_f|+|R_f|\le C\varepsilon_f .
\]

\emph{Cancellation.}
For $0<\eta<1$ set $Y=(\eta U/d)^{[m]}$. Write
$\LL H=aH+bY+R_f$ and $\dz Y=c_1H+b_1Y$ by taking
\[
 \begin{pmatrix}a-s_f&b\\c_1&b_1\end{pmatrix}
 =\frac{\begin{pmatrix}f_0\\ \dz Y\end{pmatrix}\begin{pmatrix}\bar H&Y\end{pmatrix}}
 {|H|^2+Y^2}
\]
with zero matrix at $H=Y=0$. As $|\nabla U|,|\eta U/d|\le(|H|^2+Y^2)^{1/(2m)}$,
\eqref{bel} and $|\dz Y|\le C(\eta/d)|\eta U/d|^{m-1}|\nabla U|$ give
\begin{equation}\label{corr:entries}
 d(|a-s_f|+|b|)\le C\eta^{1-p}(Kd)^p,\qquad
 d(|c_1|+|b_1|)\le C\eta .
\end{equation}
For $w\in\C$ define the real-linear maps
$D_w z=\mu wz+(\nu\bar w-w)\bar z$, $A_w z=az+D_w(c_1z)$.
Since $Y$ is real, $\LL(wY)=Y\LL w-D_w(\dz Y)$. Thus, setting
$\mathcal Q(w)=b+D_w(b_1)+A_w(w)$, we obtain
\[
 \LL(H-wY)=A_w(H-wY)+(\mathcal Q(w)-\LL w)Y+R_f .
\]

\emph{The fixed point.}
Use the right inverse $\mathcal R$ of Lemma~\ref{lem:right} to
cancel the $Y$ term by $w=\mathcal R\mathcal Q(w)$. On the closed unit
ball of $L^\infty$, \eqref{corr:entries} gives
\[
 \|\mathcal R\mathcal Q(0)\|_\infty\le C\eta^{1-p}(Kd)^p,\qquad
 \Lip(\mathcal R\mathcal Q)\le
 C(\eta+\eta^{1-p}(Kd)^p+d\varepsilon_f).
\]
Choose $\eta$, then $\tau_0$, so both bounds are at most $1/2$.
The fixed point satisfies $\|w\|_\infty\le C(Kd)^p$. Set
$v=\eta^m w$ and $\beta_0=A_w(\W)/\W$. Then
\[
 (\db-\mu_0\dz)\W=\LL\W=\beta_0\W+R_f,\qquad
 d(\|\mathcal Q(w)\|_\infty+\|\beta_0\|_\infty)\le C\delta .
\]
Solve $(\db-\mu_0\dz)\sigma=\beta_0$. Apply \eqref{right:bounds}
to $w,\sigma$ and the product rule to $e^{-\sigma}\W$.
\end{proof}

\begin{lemma}\label{lem:intfactor}
Let $G\subset\R^2$ be a domain and let $U\in W^{1,p}_{\loc}(G)$
solve \eqref{eq:eig-loc} weakly in $G$. On every band $\mathcal U\subset G$
with $Kd\le\tau_0(p)$, the functions $v,\sigma$ from
Lemma~\ref{lem:corr} satisfy
\[
 \W=H-v(U/d)^{[m]}=e^\sigma(F\circ\chi)\quad\text{in }\mathcal U,
\]
where $\chi:\C\to\C$ is a $K_p$-quasiconformal homeomorphism,
$K_p=\max\{p-1,(p-1)^{-1}\}$, and $F$ is holomorphic on
$\chi(\mathcal U)$. In particular, solutions of \eqref{eq:eig-loc}
satisfy the weak unique continuation principle in $G$.
\end{lemma}

\begin{proof}
By Lemma~\ref{lem:local}(1), $U$ is locally bounded. Applying
Lemma~\ref{lem:corr} with $f=K^p U^{[p-1]}$ gives $R_f=0$
and $|\mu_0|\le(K_p-1)/(K_p+1)$ in \eqref{corr:eq}.
Extend $\mu_0$ by zero and apply the measurable Riemann mapping
and Sto\"ilow theorems \cite[Theorems~5.3.4 and~5.5.1]{AIM}.

For unique continuation, take $\mathcal U$ to be a square of side $d$.
If $U$ vanishes on a nonempty open subset of $\mathcal U$, then $F\equiv0$, so
\[
 |\nabla U|\le d^{-1}\|v\|_\infty^{1/m}|U| .
\]
Gronwall's inequality along segments gives $U=0$ in $\mathcal U$,
hence in $G$ by a chain of overlapping small squares.
\end{proof}

To obtain real boundary values for $F$ in Lemma~\ref{lem:intfactor}, we remove the angle of the
normal. Write $\Hp=\{z\in\C:\Im z>0\}$. The shear
$\mathcal S(x,y)=(x,y+\gamma(x))$ maps $I\times(0,d)$
onto $\mathcal U_\gamma(I,d)$.

\begin{lemma}\label{lem:wallfactor}
Assume $I$ is bounded and $\Lip\gamma\le L$. Write
$\mathcal U'=\mathcal U_\gamma(I',d')$ for $I'\Subset I$ and $0<d'<d$.
Suppose $U$ solves \eqref{eq:eig-loc} weakly in $\mathcal U$ with
zero trace on the bottom boundary and $U\in W^{1,p}(\mathcal U')$
for every such $\mathcal U'$. There exist $C>0$, $t>2$,
$\theta_*\in(0,\pi/2)$ and $\tau_1>0$ with the following property.

If $Kd\le\tau_1$, there are complex functions $v,\sigma$ on
$\mathcal U$ such that $\W=H-v(U/d)^{[m]}$ satisfies
\begin{equation}\label{corr}
\vert{}\mathcal{L}_{\mu,\nu}\mathcal{W}\vert{} \le C d^{-1}(Kd)^p \vert{}\mathcal{W}\vert{} \quad \text{a.e. in } \mathcal{U},
\end{equation}
and
\[
    \Vert{}v\Vert{}_{L^\infty(\mathcal{U})} + \Vert{}\sigma\Vert{}_{L^\infty(\mathcal{U})} \le C(Kd)^p.
\]
Both $v$ and $\sigma$ belong to $W^{1,t}(\mathcal U')\cap
C(\overline{\mathcal U'})$ for every such $\mathcal U'$. Moreover,
\begin{equation}\label{rep}
 \W=-\ii e^{\sigma+\A\circ\chi}(F\circ\chi),\qquad
 \chi=\Psi\circ\mathcal S^{-1},
\end{equation}
on every $\mathcal{U}'$, where $\Psi:\C\to\C$ is $K_{p,L}$-quasiconformal, satisfying $\Psi(\mathbb{H}) = \mathbb{H}$ and $\Psi(\bar z) = \overline{\Psi(z)}$ for all $z \in \mathbb{C}$;
the function $\A$ is holomorphic in
$\Hp$ with $|\Im\A|\le\theta_*<\pi/2$, and $F$ is holomorphic near
$\Psi(\overline{I'}\times[-d',d'])$ and real on $\Psi(\overline{I'})$.
The constants $C$, $t$, $\theta_*$, and $\tau_1$ depend only on $p$ and $L$.
\end{lemma}

\begin{proof}
Replacing $U,\gamma$ by $U(d\,\cdot)/d,\gamma(d\,\cdot)/d$ preserves
$H$ and replaces $K$ by $Kd$. Take $d=1$.

\emph{Step~1. Fix the source while smoothing the graph.}
On $R=J\times(0,b)$, $J\Subset I$, $b<1$, set $w=U\circ\mathcal S$.
Mollify $\gamma$ and approximate the derivatives by polynomials to
obtain real polynomials $\gamma_i\to\gamma$ uniformly on $I$, with
$\gamma_i'\to\gamma'$ a.e.\ and $\Lip(\gamma_i|_I)\le L+o(1)$. Put
$A_i=(D\mathcal S_i)^{-T}$ and
$\mathbf a_i(\xi)=A_i^T|A_i\xi|^{p-2}A_i\xi$.
Uniform coercivity and strict monotonicity give unique solutions
bounded in $W^{1,p}(R)$ of
\[
 -\Div\mathbf a_i(\nabla w_i)=K^p w^{[p-1]},\qquad
 w_i-w\in W^{1,p}_0(R).
\]
Since $\det D\mathcal S_i=1$, $U_i=w_i\circ\mathcal S_i^{-1}$
solves $-\Delta_pU_i=f_i$ with $f_i\circ\mathcal S_i=K^p w^{[p-1]}$.
Subtract the limit equation and test with $w_i-w$ to obtain
\[
 \int_R(\mathbf a_i(\nabla w_i)-\mathbf a_i(\nabla w))\cdot\nabla(w_i-w)
 \le C\|\mathbf a(\nabla w)-\mathbf a_i(\nabla w)\|_{p'}\to0
\]
by dominated convergence. Thus $w_i\to w$ in $W^{1,p}$ by monotonicity
and, for $p<2$, H\"older with the energy bound.

On smaller rectangles Lemma~\ref{lem:local} bounds $w$, hence $f_i$,
then $w_i$. Exterior vertical segments give $|w_i|+|w|\le Cy^\beta$
near the bottom. Interior compactness now gives
\[
 U_i\to U\ \text{in } C^1_{\loc}(\mathcal S(R)),\qquad
 w_i\to w\ \text{uniformly on }\overline{J'}\times[0,b']
 \quad(J'\Subset J,\ b'<b).
\]
For fixed $i$ the conformal chart $\Phi(z)=z+\ii\gamma_i(z)$ near
each bottom point transforms the equation for $U_i\circ\Phi$ into
one with weight $|\Phi'|^{2-p}$ and source $|\Phi'|^2(f_i\circ\Phi)$.
Reflect the weight evenly, the solution and source oddly. The zero
trace and testing by reflected differences give the weak equation
across the diameter. The weight is locally positive and Lipschitz
and the source locally in $L^\infty\subset L(2,1)$, so
\cite[Theorem~1]{KM} gives $C^1$ regularity up to the graph.

\emph{Step~2. Pass the correction to the limit.}
Exhaust $I\times(0,1)$ by $R_j=I_j\times(0,d_j)$,
$I_j\Subset I_{j+1}$, $1/2<d_j\uparrow1$. Approximate on $R_{j+1}$
and restrict to $R_j$. By Step~1 take a diagonal sequence with
$U_j\to U$ in $C^1_{\loc}(\mathcal U)$ and
\[
 \|w_j-w\|_{L^\infty(R_j)}+\|\gamma_j-\gamma\|_{L^\infty(I)}
 +\varepsilon_j\le j^{-1},\quad
 \varepsilon_j=K^p\|w_j^{[p-1]}-w^{[p-1]}\|_{L^\infty(R_j)} .
\]
Apply Lemma~\ref{lem:corr} on $\mathcal S_j(R_j)$, absorbing $d_j^{-m}$
into $v_j$. For $\W_j=H_j-v_j U_j^{[m]}$ the estimate for $\beta_0$ gives
\begin{equation}\label{wall:approx-corr}
 \|v_j\|_\infty+\|\sigma_j\|_\infty\le C(K^p+\varepsilon_j),\qquad
 |\LL_j\W_j|\le C(K^p+\varepsilon_j)|\W_j|+C\varepsilon_j .
\end{equation}
By~\eqref{corr:grad}, a subsequence of the pullbacks converges to
$(v,\sigma)\circ\mathcal S$ weakly in $W^{1,t}(R_n)$ and uniformly
on $\overline{R_n}$ for each $n$. Local uniform convergence of the inverse
shears gives $(v_j,\sigma_j)\to(v,\sigma)$ locally uniformly in $\mathcal U$.
Cover $B_1$ by finitely many disks of radius $1/2$ and let $n\to\infty$.
Rescaling gives, for every $B_d$,
\begin{equation}\label{wall:grad}
 \|\nabla\sigma\|_{L^t(B_d\cap\mathcal U)}
 \le C d^{2/t-1}(Kd)^p .
\end{equation}
Since $U_j\to U$ in $C^1_{\loc}$, \eqref{wall:approx-corr} gives
local uniform bounds for $\W_j$ and $\LL_j\W_j$. Step~4 of
Lemma~\ref{lem:right} gives $\W_j\rightharpoonup\W$ in $W^{1,t}_{\loc}$
along a subsequence. On $\{|\nabla U|>0\}$ local uniform convergence
of the coefficients and lower semicontinuity on measurable subsets
give \eqref{corr}. On $\{|\nabla U|=0\}$, Lemma~\ref{lem:bel}
gives $K^p U^{[p-1]}=0$ a.e., and $v=0$ if $K=0$. Hence $\W$ and
its derivatives vanish a.e.\ there.

\emph{Step~3. Straighten the equation and remove the boundary phase.}
Set $u_j^*=(e^{-\sigma_j}\W_j)\circ\mathcal S_j$,
$\lambda_j=\mu_{0,j}\circ\mathcal S_j$. By the chain rule and
\eqref{corr:eq},
\[
 \widetilde\mu_j=
 \frac{\db\mathcal S_j+\lambda_j\overline{\dz\mathcal S_j}}
      {\dz\mathcal S_j+\lambda_j\overline{\db\mathcal S_j}},\qquad
 |(\db-\widetilde\mu_j\dz)u_j^*|\le C\varepsilon_j .
\]
Indeed, $\det D\mathcal S_j=1$ and the denominator has modulus at
least $1-k_0 k_S$, where $k_0=|p-2|/p$ and
$k_S=(L+1)/\sqrt{4+(L+1)^2}$. Thus
$|\widetilde\mu_j|\le(k_0+k_S)/(1+k_0k_S)<1$.
Extend by zero in $\Hp$ and by conjugate reflection below.
The solutions $\Psi_j$ for this coefficient fixing $0,1,\infty$
are symmetric by uniqueness. By \cite[Theorems~5.3.4 and~3.9.4]{AIM},
along a subsequence, $\Psi_j\to\Psi$ and $\Psi_j^{-1}\to\Psi^{-1}$
locally uniformly. By \cite[Theorems~3.8.1--3.8.2]{AIM},
\begin{equation}\label{wall:dbarV}
 V_j=u_j^*\circ\Psi_j^{-1},\qquad
 |\partial_{\bar w}V_j|\le C\varepsilon_j|D\Psi_j^{-1}| .
\end{equation}

On the graph the zero trace gives
$\ii\W_j=|\nabla U_j|^{m-1}U_{j,X_2}(1-\ii\gamma_j')$.
For $j\ge2$ take $0\le\zeta_j\le1$ in $C_c^\infty(I_j)$ equal to
one on $I_{j-1}$. To make the trace real, set
\begin{align*}
 a_j(\Psi_j(x))&=-\zeta_j(x)\big(\arctan\gamma_j'(x)
                  +\Im\sigma_j(\mathcal S_j(x,0))\big),\\
 \A_j(w)&=\frac1\pi\int_\R\frac{a_j(t)}{t-w}\dd t,\qquad
 F_j=\ii e^{-\A_j}V_j .
\end{align*}
Extended by zero, $a_j$ is H\"older by Morrey and quasiconformality,
with support in a fixed bounded interval and
$\|a_j\|_\infty\le\arctan(L+1)+C(K^p+\varepsilon_j)\le\theta_*<\pi/2$
for small $K$ and large $j$. The imaginary part of $\A_j$ is the
Poisson extension of $a_j$. Subtracting $a_j(x)$ near $t=x$ in the
real part gives continuity there. Thus $F_j$ is continuous and real
on $\Psi_j(I_{j-1})$.

\emph{Step~4. Reflect and remove the error.}
Fix $I'\Subset J\Subset I''\Subset I$ and $d'<d''<b_*<1$.
For large $j$, $I''\subset I_{j-1}$. Put
\[
 O=\Psi(J\times(-d'',d'')),\quad O^+=O\cap\Hp,\quad
 R_*=I''\times(0,b_*).
\]
By local uniform convergence, $\Psi_j^{-1}(\overline O)$ lies in a fixed
compact subset of $I''\times(-b_*,b_*)$ for large $j$.
For $y>0$, direct integration gives
\[
 |\Re\A_j(x+\ii y)|\le C+\frac{\theta_*}{\pi}\log(1+y^{-2}),\qquad
 |e^{-\A_j}|\le C(1+y^{-\alpha}),\quad \alpha=2\theta_*/\pi<1 .
\]
Let $G_j'=e^{-\A_j}$, $G_j(\ii)=0$. Since $\Re G_j'>0$ on $\Hp$,
integration along segments gives injectivity. Integrating at height
one and then vertically bounds $G_j$ uniformly on $O^+$. Hence by
the area formula and distortion,
\[
 \int_{O^+}|e^{-\A_j}|^2=|G_j(O^+)|\le C,\qquad
 \int_{O^+}|D\Psi_j^{-1}|^2\le C|R_*| .
\]
Reflect $F_j$ by conjugation. Continuity cancels the boundary terms
from integration over $|\Im w|>\eta$ as $\eta\downarrow0$. Thus
by \eqref{wall:dbarV} and Cauchy--Schwarz,
\begin{equation}\label{check}
 \|\partial_{\bar w}F_j\|_{L^1(O)}\le C\varepsilon_j,\qquad
 h_j=F_j-\mathcal C(\one_O\partial_{\bar w}F_j)
 \quad\text{is holomorphic in }O
\end{equation}
by Weyl's lemma, with $\|h_j-F_j\|_{L^1(O)}=o(1)$ since $1/|w|$
is locally integrable.

For $w=\Psi_j(z)\in O^+$ put $y=\Im w$ and
$M_j=\|U\circ\mathcal S\|_{L^\infty(R_*)}+j^{-1}$.
Step~2 and Lemma~\ref{lem:local}(3) give
$|\nabla U_j(\mathcal S_j(z))|\le CM_j/\Im z$, while distortion gives
$y\le C(\Im z)^{1/K_{p,L}}$. Thus for
$0<s<(1+mK_{p,L}+\alpha)^{-1}$,
\[
 |F_j(w)|\le CM_j^m(1+y^{-mK_{p,L}-\alpha}),\qquad
 \int_O|h_j|^s\le CM_j^{ms}+o(1).
\]
By the submean inequality and Montel's theorem, a diagonal subsequence gives
$\A_j\to\A$ locally uniformly on $\Hp$ and $h_j\to F$ locally
uniformly on each $O$ in an exhaustion. The limits agree on
overlaps since $h_j-F_j\to0$ in $L^1(O)$. Reflection gives the
symmetry of $F$, and interior convergence gives~\eqref{rep}.
Rescaling by $d\Psi(z/d),\A(w/d),F(w/d)$ gives
\begin{equation}\label{wall:bounds}
 \sup_{\Psi(\overline{I'}\times[-d',d'])}|F|
 \le C d^{-m}\|U\|_{L^\infty(\mathcal U)}^m,\qquad
 |\Re\A(w)|\le C(1+|\log(\Im w/d)|).
\end{equation}
Here $C$ also depends on the scaled rectangles.
If $F\equiv0$, then $|\nabla U|\le C|U|/d$. Gronwall on vertical
segments from the graph and Lemma~\ref{lem:intfactor} give $U\equiv0$.
\end{proof}

\subsection{A local bound for nodal length}

For a local solution $U$, let $Z_U$ denote its zero set in the
original open set, before extension by zero.
On $Z_U$ we have $\W=H=|\nabla U|^{m-1}(U_{X_1}-\ii U_{X_2})$
since $(U/d)^{[m]} = 0$. Thus $\chi$ maps every singular zero of $U$
to a zero of $F$. We use $F'/F$ to estimate the length of the
regular nodal arcs.

\begin{proposition}\label{prop:terminal}
Let $G=\R^2$ or $G=D_\gamma:=\{(x,y)\in\R^2:y>\gamma(x)\}$,
where $\gamma(0)=0$ and $\Lip\gamma\le L$.
There exist $R_0>1$ and $C,\tau>0$, 
such that every weak solution $U\in W^{1,p}(B_{R_0}\cap G)$
of \eqref{eq:eig-loc} with $K\le\tau$, $U\not\equiv0$ in
$B_1\cap G$ and
\[
 U(0)=0 \quad\text{if }G=\R^2,\qquad
 U|_{B_{R_0}\cap\partial G}=0 \quad\text{if }G=D_\gamma,
\]
satisfies
\begin{equation}\label{terminal}
 \HH^1(Z_U\cap B_1)
 \le C\left(1+\log
 \frac{C\|U\|_{L^q(B_{R_0}\cap G)}}
      {\|U\|_{L^\infty(B_1\cap G)}}\right).
\end{equation}
Here $q=2\max\{1, p-1\}$, and the constants $R_0, C,\tau$ depend only on $p$ and $L$.
\end{proposition}

\begin{proof}
Normalize $\|U\|_{L^q(B_{R_0}\cap G)}=1$ and set
$M_1=\|U\|_{L^\infty(B_1\cap G)}$. In the interior we take $R_0=4$.

\emph{Step~1. Size of the holomorphic factor.}
For a boundary chart take $d=20(1+L)$,
$\mathcal U_\gamma((-d,d),d)\subset B_{R_0/2}$ and $\tau R_0\le1$,
with $\tau d$ small enough for Lemma~\ref{lem:wallfactor}. Set
\[
 \mathcal U_{\rm in}=\mathcal S(B_{d/4}\cap\Hp),\qquad
 \Omega_{\rm in}=\Psi(B_{d/4}),\quad
 \Omega_{\rm mid}=\Psi(B_{d/2}),\quad
 M_F=\sup_{\Omega_{\rm in}}|F|.
\]
For $X=\mathcal S(x,y)\in B_{3/2}\cap G$ the segment $\mathcal S(x,t)$,
$0<t\le y$, lies in $\mathcal U_{\rm in}$ since $|(x,t)|\le(1+L)|X|$.
Lemma~\ref{lem:local}(1) and \eqref{wall:bounds} give
$M_1+\sup_{\Omega_{\rm mid}}|F|\le C_0$.

For any $X=\mathcal S(x,y)\in\mathcal U_{\rm in}$ put $w=\chi(X)$.
H\"older continuity of $\Psi^{-1}$ gives $y\le C(\Im w)^{1/K_*}$
with $K_*=K_{p,L}$. Thus \eqref{rep} and \eqref{wall:bounds} give,
for some $B=B(p,L)>0$,
\begin{equation}\label{term:grad}
 |\nabla U(X)|\le C(1+y^{-B})M_F^{1/m}+C|U(X)|.
\end{equation}
Choose $X_*=\mathcal S(x_*,y_*)\in B_1\cap G$ with $|U(X_*)|\ge M_1/2$.
By \eqref{dec} at $\mathcal S(x_*,0)$, for $s=(c_0M_1)^{1/\beta}$
and $c_0$ small,
\[
 \sup_{0<t\le s}|U(\mathcal S(x_*,t))|\le Cc_0M_1<M_1/2 .
\]
Thus $s<y_*\le1+L$. Gronwall on $[s,y_*]$ in \eqref{term:grad}
gives $M_1/2\le Cc_0M_1+Cs^{-B}M_F^{1/m}$. Decreasing $c_0$ yields
\begin{equation}\label{term:MFlower}
 M_F\ge cM_1^{m(1+B/\beta)}.
\end{equation}

In the interior, $B_2\subset(-2,2)^2\subset B_4$. Apply
Lemma~\ref{lem:intfactor} on this square with
$4\tau\le\min\{1,\tau_0(p)\}$. Take $K_*=K_p$ and set
\[
 \mathcal U_{\rm in}=B_{3/2},\quad \Omega_{\rm in}=\chi(B_{3/2}),
 \quad\Omega_{\rm mid}=\chi(B_2),\quad M_F=\sup_{\Omega_{\rm in}}|F|.
\]
Lemma~\ref{lem:local}(1),(3) bounds $|F|$ on $\Omega_{\rm mid}$.
The factorization gives \eqref{term:grad} with $B=0$.
Gronwall along radii from $U(0)=0$ gives \eqref{term:MFlower}.

\smallskip
\noindent\emph{Step~2. Logarithmic derivative.}
Map $\Omega_{\rm mid}$ conformally to $\mathbb D$ by $\phi$
with $\phi(\chi(0))=0$. In the two cases the maps
\[
 (2/d)\Psi^{-1}\circ\phi^{-1},\qquad
 \tfrac12\chi^{-1}\circ\phi^{-1}
\]
are $K_*$-quasiconformal disk maps fixing $0$ and mapping
$\phi(\Omega_{\rm in})$ into $B_{3/4}$. By Mori's estimate
\cite[(1.1)]{Prause}, after replacing $\chi,F$ by
$\phi\circ\chi,F\circ\phi^{-1}$ we have
$\phi(\Omega_{\rm in})\subset B_{r_1}\Subset B_{r_2}\Subset\mathbb D$
with fixed radii.

Put $\Lambda=1+\log(C_0/M_1)$. Removing all zeros in $B_{r_2}$
with multiplicities, write
\[
 F/C_0=F_0\prod_{j=1}^N\frac{w-a_j}{1-\bar a_j w},
 \qquad |F_0|\le1\quad\text{on }\mathbb D
\]
by the maximum principle on disks increasing to $\mathbb D$.
Each factor has modulus at most $(r_1+r_2)/(1+r_1r_2)$ on
$B_{r_1}$. By \eqref{term:MFlower},
\[
 \inf_{B_{r_1}}(-\log|F_0|)+N\log\frac{1+r_1r_2}{r_1+r_2}
 \le\log(C_0/M_F)\le C\Lambda .
\]
Harnack and the gradient estimate for $-\log|F_0|$ on $B_{r_2}$
bound $|F_0'/F_0|$ on $B_{r_1}$. Logarithmic differentiation gives
\begin{equation}\label{term:ptwise}
 |F'/F|\le C\Lambda+\sum_{j=1}^N |w-a_j|^{-1}
 \quad\text{on }B_{r_1}\setminus F^{-1}(0).
\end{equation}
The inverse chart on $\mathbb D$ has bounded image, using
$\mathcal S\circ\Psi^{-1}\circ\phi^{-1}$ across the diameter.
Distortion bounds its Dirichlet integral. Step~4 of
Lemma~\ref{lem:right} on a finite cover yields
$\|D\chi^{-1}\|_{L^t(B_{r_1})}\le C$ for some $t>2$.
With $t'=t/(t-1)<2$, \eqref{term:ptwise} gives
$\|F'/F\|_{L^{t'}(B_{r_1})}\le C(\Lambda+N)\le C\Lambda$.
For $E=\{X\in\mathcal U_{\rm in}:F(\chi(X))=0\}$, change variables
using $|D\chi|=J_\chi |D\chi^{-1}|\circ\chi$ to obtain
\begin{equation}\label{term:logder}
 \#E\le N,\qquad
 \int_{\mathcal U_{\rm in}\setminus E}
 \frac{|D(F\circ\chi)|}{|F\circ\chi|}
 \le\int_{B_{r_1}}|F'/F|\,|D\chi^{-1}|\le C\Lambda .
\end{equation}

\smallskip
\noindent\emph{Step~3. Nodal arcs.}
On $\mathcal U_{\rm in}\setminus E$ define
$n_F=(n_1,n_2)\in C\cap W^{1,2}_{\loc}$ by
\[
 n_1-\ii n_2=\frac{F\circ\chi}{|F\circ\chi|}
 \begin{cases}-\ii,&G=D_\gamma,\\ 1,&G=\R^2.\end{cases}
\]
At each nodal point in this set, $\W=H\ne0$. Thus the arcs are $C^1$ and,
by the two factorizations for small $\tau$,
\[
 n_F\cdot\nabla U/|\nabla U|\ge
 \cos(\theta_*+\|\sigma\|_\infty)\ge c>0
\]
with $\theta_*=0$ in the interior. Test
$D\sign(U)=2(\nabla U/|\nabla U|)\HH^1\lfloor Z_U$
by $\eta n_F$ for compactly supported Lipschitz $0\le\eta\le1$
off $E$, using uniform and $W^{1,1}$ mollification.
By \eqref{term:logder},
\begin{equation}\label{term:div}
 2c\int_{Z_U}\eta\dd\HH^1
 \le-\int\sign(U)\Div(\eta n_F)
 \le\int|\nabla\eta|+C\Lambda .
\end{equation}
Take $\eta_0\in C_c^\infty(B_{3/2})$ equal to one on $B_1$,
$0\le\eta_0\le1$. Let $\xi$ increase smoothly from zero to one
on $[1,2]$, constant outside, and set
\[
 \eta_h=\eta_0\,\xi\big((X_2-\gamma(X_1))/h\big)
       \prod_{z\in E}\xi(|X-z|/h),
 \qquad \int|\nabla\eta_h|\le C(1+h\#E).
\]
Indeed, the graph strip has area $O(h)$ and each annulus area
$O(h^2)$. Omit the graph factor in the interior.
Since $E$ is finite, letting $h\downarrow0$ in \eqref{term:div}
and applying Fatou's lemma gives
\[
 \HH^1(Z_U\cap B_1)\le\liminf_{h\downarrow0}
      \int_{Z_U}\eta_h\dd\HH^1\le C\Lambda .\qedhere
\]
\end{proof}

\section{Singular zeros and nodal domains}\label{sec:singular}

Throughout this section, $\Omega\subset\R^2$ is an arbitrary
bounded connected open set and $(\lambda,u)$ is an eigenpair
of~\eqref{eq:eigen}. We prove the upper bounds in
Theorem~\ref{thm:singular}.

\begin{lemma}\label{lem:domain}
For each nodal domain $D$ of $u$, we have $u|_D\in W^{1,p}_0(D)$ and
\[
 \int_D|\nabla u|^p=\lambda\int_D|u|^p,\qquad
 |D|\ge\pi\lambda_{1,p}(B_1)^{2/p}\lambda^{-2/p}.
\]
\end{lemma}

\begin{proof}
Replacing $u$ by $-u$ if necessary, assume that $u>0$ in $D$.
Choose $\phi_j\in C_c^\infty(\Omega)$ such that
$\phi_j\to u$ in $W^{1,p}(\Omega)$.
Since $u$ is continuous in $\Omega$ and $D$ is relatively closed
in $\{u>0\}$, the functions
\[
 \min\{(u-1/j)_+,\phi_j^+\}|_D
\]
have compact support in $D$ and hence belong to $W^{1,p}_0(D)$.
By continuity of truncation they converge to $u|_D$ in $W^{1,p}(D)$,
so $u|_D\in W^{1,p}_0(D)$.
Testing~\eqref{eq:eigen} with $u\one_D$ gives the identity.

Thus, by the Faber--Krahn inequality~\cite[(1.1), p.~52]{FMP},
$\lambda\ge\lambda_{1,p}(D)\ge(\pi/|D|)^{p/2}\lambda_{1,p}(B_1)$.

For $v\in C_c^\infty(B_1)$, integration from both ends of a horizontal
chord $I$ and H\"older's inequality give
\[
 2|v|\le\int_I|\partial_1v|,\qquad
 \|v\|_{L^p(I)}\le(|I|/2)\|\partial_1v\|_{L^p(I)}.
\]
Since $|I|\le2$, integration in $y$ and density give $\lambda_{1,p}(B_1)\ge1$.
\end{proof}

\begin{lemma}\label{lem:index}
Each $z\in\Sigma_u$ is isolated in $\{\nabla u=0\}$ and
$\operatorname{ind}_z(\nabla u)=-d_z$ for some integer $d_z\ge1$.
\end{lemma}

\begin{proof}
By \eqref{bel} and Step~4 of Lemma~\ref{lem:right},
$H\in W^{1,t}_{\loc}$ for some $t>2$. Thus
$\nabla u=|H|^{1/m-1}\overline H$ is locally
H\"older continuous. Apply Mercuri~\cite[Theorem~I(iii), pp.~6--7]{MercuriII}
with $f(x,s,\xi)=\lambda|s|^{p-2}s$, for which $|f|=\lambda|s|^{p-1}$.
\end{proof}

\begin{proof}[Proof of the upper bound in Theorem~\ref{thm:singular}]
Summing the area estimate in Lemma~\ref{lem:domain}
over all nodal domains gives
\[
 \pi\lambda_{1,p}(B_1)^{2/p}\lambda^{-2/p}\mathcal N(u)
 \le\sum_D|D|\le|\Omega|.
\]
By Lemma~\ref{lem:index} and
\cite[Lemma~3.1, p.~577, and pp.~586--588]{AM},
the nodal set near each $z\in\Sigma_u$ consists of
$2(d_z+1)$ simple arcs meeting at $z$ and separating
sectors of alternating sign.

Fix a nonempty finite subset $S\subseteq\Sigma_u$.
Consider the bipartite multigraph whose vertices are the points
of $S$ and the nodal domains $D$ with $\partial D\cap S\ne\varnothing$.
For each sector at $z$ contained in $D$, draw an edge
between $z$ and $D$.

In disjoint neighborhoods of the points of $S$, draw a simple arc
from each $z$ into each of its sectors. Within each nodal domain
reached, join the endpoints by a finite polygonal tree. Stop each
arc where it first meets the tree and contract the tree to a vertex
(Figure~\ref{fig:nodal-graph}).

\begin{figure}[htbp]
\centering
\begin{tikzpicture}[
  font=\small, line cap=round, line join=round,
  zero line/.style={draw=black!60, thin, dash pattern=on 2.3pt off 2pt},
  sector arc/.style={draw=black, line width=.65pt},
  tree/.style={draw=teal!72!black, line width=1.65pt},
  tip/.style={circle, fill=teal!72!black, inner sep=0pt,
              minimum size=3.2pt},
  singular/.style={circle, fill=black, inner sep=0pt, minimum size=4.4pt},
  domain vertex/.style={circle, draw=black, line width=.65pt,
                        fill=white, minimum size=14pt, inner sep=0pt},
  point label/.style={inner sep=1pt}
]
% Left: the interior zero set of sin(pi x) sin(pi y) on (0,3) x (0,2).
\begin{scope}[x=1.85cm,y=1.85cm]
  \draw[black!65] (-1.5,-1) rectangle (1.5,1);
  \draw[zero line] (-1.5,0)--(1.5,0) (-.5,-1)--(-.5,1) (.5,-1)--(.5,1);
  \foreach \s/\i in {-1/1,1/2}{
    \foreach \t in {-1,1}{
      \draw[sector arc] (1.06*\s,.51*\t)--(.5*\s,0)--(.23*\s,.51*\t);
      \node[tip] at (1.06*\s,.51*\t) {};
      \node[tip] at (.23*\s,.51*\t) {};
    }
    \node[singular] at (.5*\s,0) {};
    \node[point label,fill=white] at (.5*\s,-.335) {$z_{\i}$};
  }
  \foreach \t/\outside/\inside in {1/-/+,-1/+/-}{
    \draw[tree] (-.23,.51*\t)--(.23,.51*\t);
    \node at (-1.06,.76*\t) {$\outside$};
    \node at (0,.76*\t) {$\inside$};
    \node at (1.06,.76*\t) {$\outside$};
  }
\end{scope}
\draw[->,>=stealth, line width=.68pt] (3.17,0)--(4.36,0);
% Right: the two nontrivial trees have been contracted.
\begin{scope}[shift={(7.60,0)},x=2.5cm,y=2.5cm]
  \fill[teal!11] (-.5,0)--(0,.55)--(.5,0)--(0,-.55)--cycle;
  \foreach \s/\i in {-1/1,1/2}{
    \foreach \t in {-1,1}{
      \draw[sector arc] (1.06*\s,.55*\t)--(.5*\s,0)--(0,.55*\t);
    }
    \node[singular] at (.5*\s,0) {};
    \node[point label] at (.5*\s,-.215) {$z_{\i}$};
  }
  \foreach \t/\outside/\inside in {1/-/+,-1/+/-}{
    \node[domain vertex] at (-1.06,.55*\t) {$\outside$};
    \node[domain vertex] at (0,.55*\t) {$\inside$};
    \node[domain vertex] at (1.06,.55*\t) {$\outside$};
  }
\end{scope}
\end{tikzpicture}
\caption{The dashed lines mark the nodal set. The two thick segments
contract to the top and bottom vertices of the shaded face.}
\label{fig:nodal-graph}
\end{figure}
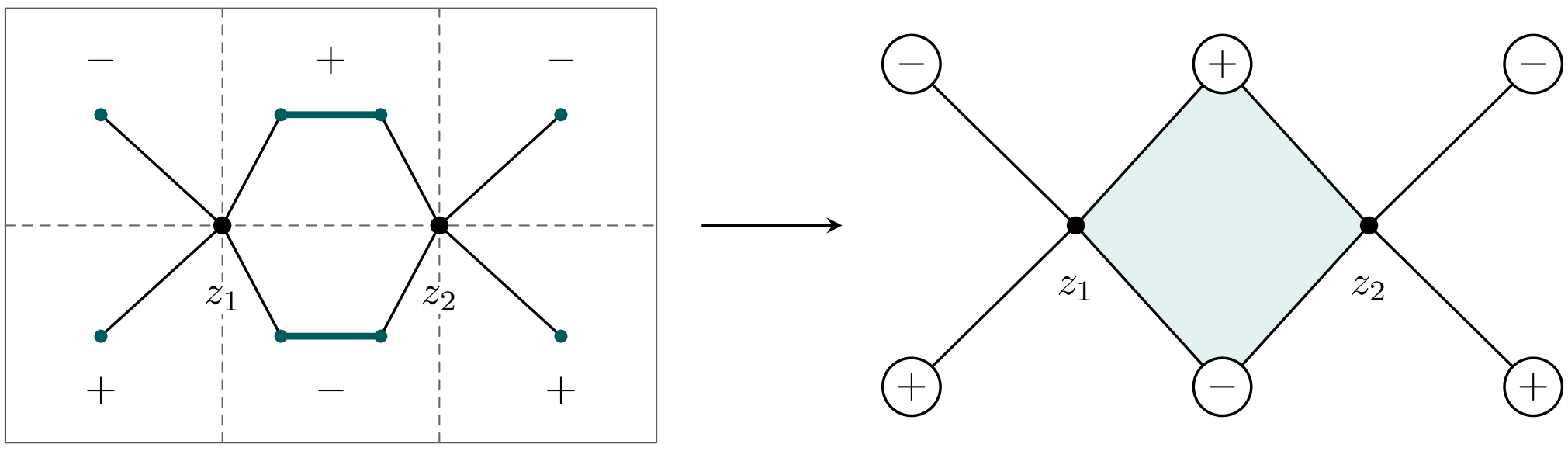

The cyclic order of the edges at each $z$ is preserved.
Since consecutive edges lead to nodal domains of opposite signs,
every facial walk visits at least two distinct domain vertices
and hence has length at least four.

For each connected component with $V$ vertices, $E$ edges
and $F$ faces, summing the lengths of the facial walks gives
$4F\le2E$. By Euler's formula,
\[
 2=V-E+F\le V-\frac E2,
\]
and hence $E\le2V-4$.

Summing over the components gives
\[
 2\#S+2\sum_{z\in S}d_z
 =\sum_{z\in S}\deg z
 \le2(\#S+\mathcal N(u))-4.
\]
Since $d_z\ge1$, it follows that
\[
 \#S\le\sum_{z\in S}d_z\le\mathcal N(u)-2.
\]
As $S$ was arbitrary, $\Sigma_u$ is finite and is empty
if $\mathcal N(u)\le2$. Therefore,
\begin{equation}\label{eq:singular-count}
 \#\Sigma_u\le\sum_{z\in\Sigma_u}d_z
 \le\max\{\mathcal N(u)-2,0\}
 \le\frac{|\Omega|\lambda^{2/p}}{\pi\lambda_{1,p}(B_1)^{2/p}}.
\end{equation}
\end{proof}

\section{Weighted mass estimates for the planar \texorpdfstring{$p$}{p}-Laplacian}\label{sec:weighted}

Recall that $m=\max\{1,p-1\}$ and $q=2m$.
Propositions~\ref{prop:intmass} and~\ref{prop:wallmass} compare
the weighted $L^q$ mass on a disk with that on a surrounding annulus,
in the interior and at a Lipschitz boundary, respectively.
These estimates yield the subharmonicity of the logarithmic limits
in Proposition~\ref{prop:profiles}.

\subsection{The gradient frame and the interior estimate}\label{sec:intmass}

Let $U\in W^{1,p}_{\loc}(G)$ solve~\eqref{eq:eig-loc} in an open set
$G\subset\R^2$, and let $T\in C^2(G;\R)$ satisfy $|\nabla T|>0$.
Write $J(x,y)=(-y,x)$ and set
\[
 e=\frac{\nabla T}{|\nabla T|},\qquad
 \kappa=\left(\frac{K}{|\nabla T|}\right)^p,\qquad
 L_T=\frac{|D^2T|}{|\nabla T|}.
\]
Where $\nabla U\ne0$, write $\vartheta=\arg\nabla U$ and $\theta=\vartheta-\arg\nabla T$ locally. Set
\[
 D_U=(|\nabla T|U)^{[m]}-(\partial_eU)^{[m]}.
\]
Then $D_U=0$ precisely when $\partial_e(e^{-T}U)=0$.
We correct the modulus and angle of the gradient so that the nonlinear
error in~\eqref{frame} vanishes when $D_U=0$.
Lemma~\ref{lem:transport} controls the weighted square of $D_U$ by the
energy, allowing us to absorb this error for small $\kappa$ in
Proposition~\ref{prop:intmass}.

\begin{lemma}\label{lem:frame}
For $\kappa\le1$, set
\[
 b(\kappa)=\frac1{2\pi}\int_0^{2\pi}
 \frac{\cos^2 t+(p-1)\sin^2 t}{p-1+\kappa|\cos t|^p}\dd t.
\]
There exist bounded $C^1$ functions $f(\theta,\kappa)$,
$\phi(s,\kappa)$, and $F_0(\theta,\kappa)$ with $f,F_0$ periodic of
period $\pi$ in $\theta$ and
$1-s\partial_s\phi,\,1+\partial_\theta F_0\in[c_p,C_p]$ such that
\[
\begin{gathered}
 R=\log|\nabla U|+f(\theta,\kappa)
   +\phi\bigl(|\nabla T|U/|\nabla U|,\kappa\bigr)-T,\\
 \Theta=\vartheta+F_0(\theta,\kappa),\qquad
 Z_T=J\nabla\Theta-b(\kappa)^{-1}\nabla T
\end{gathered}
\]
satisfy, a.e.\ on $\{\nabla U\ne0\}$,
\begin{equation}\label{frame}
\begin{aligned}
 |\nabla R-\M Z_T|
 &\le C_p\big(L_T+\kappa|\nabla T|\,|\nabla U|^{-m}|D_U|\big),\\
 \big|\partial_e\log|\nabla U|-|\nabla T|\big|+|\partial_e\cos\theta|
 &\le C_p\big(L_T+|Z_T|+\kappa|\nabla T|\,|\nabla U|^{-m}|D_U|\big).
\end{aligned}
\end{equation}
Here $\M$ is measurable and satisfies, a.e.\ on $\{\nabla U\ne0\}$,
\[
 |\M|\le C_p,\qquad \M v\cdot v\ge c_p|v|^2\quad(v\in\R^2).
\]

\end{lemma}

\begin{proof}
On $\{\nabla U\ne0\}$ put $n=\nabla U/|\nabla U|$ and
$\xi=|\nabla T|U/|\nabla U|$. The model relation is $\xi=\cos\theta$,
and its error is measured by
\[
 \xi^{[m]}-(\cos\theta)^{[m]}=|\nabla U|^{-m}D_U.
\]

\emph{The angle.} Set
\[
 a=\frac{p-1+\kappa|\cos\theta|^p}{\cos^2\theta+(p-1)\sin^2\theta},
 \qquad B_n=I+\frac{2-p}{p-1}n\otimes n.
\]
We choose $a$ so that $a(e\cdot B_ne)=1+\kappa|\cos\theta|^p/(p-1)$.
Since $b$ is the mean of $a^{-1}$, the function
\[
 F_0(\theta,\kappa)=b^{-1}\int_0^\theta a(t,\kappa)^{-1}\dd t-\theta
\]
is $\pi$-periodic, with $1+\partial_\theta F_0=(ab)^{-1}\in[c_p,C_p]$.
The derivatives of $\arg\nabla T$, $\log|\nabla T|$ and $\kappa$
are bounded by $C_p L_T$. Thus
\begin{equation}\label{frame:theta}
 J\nabla\theta=a(|\nabla T|e+bZ_T)+O_p(L_T),\qquad
 |\partial_e\cos\theta|\le C_p(|Z_T|+L_T).
\end{equation}
The curl and divergence identities in the proof of Lemma~\ref{lem:bel}
now give
\begin{equation}\label{frame:logg}
 \nabla\log|\nabla U|
 =aB_n(|\nabla T|e+bZ_T)
  -\frac{\kappa|\nabla T|}{p-1}\xi^{[p-1]}n+O_p(L_T).
\end{equation}
Taking the scalar product with $e$ yields
\[
 \partial_e\log|\nabla U|-|\nabla T|
 =\frac{\kappa|\nabla T|\cos\theta}{p-1}
  \big((\cos\theta)^{[p-1]}-\xi^{[p-1]}\big)+O_p(|Z_T|+L_T).
\]
For $p\ge2$ the difference in parentheses equals $-|\nabla U|^{-m}D_U$.
For $1<p<2$, scaling $|t^{[p-1]}-1|\le2|t-1|$ gives
\[
 |s|\,|s^{[p-1]}-\xi^{[p-1]}|\le2|s|^{p-1}|s-\xi|
 \quad(s=\cos\theta).
\]
This proves the second bound in~\eqref{frame}.

\emph{The source term.} Take $0\le\zeta\le1$ smooth, equal to one
on $[-2,2]$ and supported in $[-3,3]$. Set
\[
 \phi(s,\kappa)=\int_0^s
 \frac{\zeta(v)\kappa v^{[p-1]}}{p-1+\kappa|v|^p}\dd v,\qquad
 h(s,\kappa)=1-s\partial_s\phi\in[c_p,1].
\]
Since $\nabla\xi=|\nabla T|n-\xi\nabla\log|\nabla U|+O_p(|\xi|L_T)$,
the coefficient of $|\nabla T|n$ from the source in~\eqref{frame:logg}
and the correction $\phi$ is
\[
 \partial_s\phi(\xi,\kappa)-\frac{\kappa h(\xi,\kappa)}{p-1}\xi^{[p-1]}
 =-\frac{\kappa(1-\zeta(\xi))}{p-1}\xi^{[p-1]}
 =O_p(\kappa|\nabla U|^{-m}|D_U|).
\]
Indeed, for $|\xi|\ge2$ we have $|\xi|^{p-1}\le C_p|\nabla U|^{-m}|D_U|$.
Also $|\partial_s h|\le C_p\kappa|s|^{m-1}$, so
\[
 |h(\xi,\kappa)-h(\cos\theta,\kappa)|
 \le C_p\kappa|\nabla U|^{-m}|D_U|.
\]

\emph{The tangential term.} Choose
\[
 f(\theta,\kappa)=(2-p)\int_{\cos\theta}^1
 \frac{v\dd v}{p-1+\kappa|v|^p}.
\]
Then $h(\cos\theta,\kappa)B_ne=a^{-1}e+\partial_\theta f\,Je$.
By~\eqref{frame:theta}, the two components of
$a|\nabla T|h(\cos\theta,\kappa)B_ne$ cancel against $-\nabla T$
and the leading term of $\nabla f$, respectively. This gives the first
bound in~\eqref{frame} with
\[
 \M=ab\big(h(\xi,\kappa)B_n-\partial_\theta f\,J\big),\qquad
 \M v\cdot v=ab h(\xi,\kappa)B_nv\cdot v\ge c_p|v|^2.
\]
The formulas give the stated bounds and periodicity, including
bounded $\kappa$-derivatives.
\end{proof}

The quantity $D_U$ in~\eqref{frame} controls the mass. Write
$\mathcal X=\nabla T/|\nabla T|^2$, so
$\mathcal X f=|\nabla T|^{-1}\partial_e f$. On all of $G$,
\begin{equation}\label{eq:recover}
 |\nabla T|^q|U|^q\le 2\big(|\nabla U|^q+|D_U|^2\big).
\end{equation}
In the following integrals over $G$, set $Z_T=0$ on $\{\nabla U=0\}$.

\begin{lemma}\label{lem:transport}
Let $\eta\in C_c^{0,1}(G)$ and $g\in C^\infty(G;\R)$. Suppose that
\[
 \sup|\nabla T|\le C_0\inf|\nabla T|,\qquad
 \kappa+|\Div\mathcal X|+|\mathcal X g|\le\varepsilon(p)
\]
on $\operatorname{supp}\eta$, where $C_0 > 1$ and $\varepsilon(p)>0$ is sufficiently small. Then
\begin{equation}\label{trans}
\begin{aligned}
 \int\eta^2 e^{-q(T+g)}|\nabla T|^2|D_U|^2
 &\le C(p,C_0)\int\eta^2 e^{-q(T+g)}|\nabla U|^q(L_T^2+|Z_T|^2)\\
 &\quad+C(p,C_0)\int|\nabla\eta|^2 e^{-q(T+g)}\big(|\nabla U|^q+|\nabla T|^q|U|^q\big).
\end{aligned}
\end{equation}
\end{lemma}

\begin{proof}
Put $v=e^{-T}U$ and $w=e^{-T}\mathcal X U$. Since $\mathcal Xv=w-v$,
we use the convexity remainder
\[
 F=\frac{|v|^q-|w|^q}{q}-w^{[q-1]}(v-w).
\]
By homogeneity and quadratic vanishing along $v=w$ on $|v|+|w|=1$,
\[
 cF\le |v^{[m]}-w^{[m]}|^2=e^{-qT}|\nabla T|^{-q}|D_U|^2\le CF,
 \qquad |w|^{m-1}|v-w|\le C\sqrt F.
\]
Lemma~\ref{lem:bel} gives $w^{[m]}\in W^{1,2}_{\loc}$, since
$(\partial_eU)^{[m]}$ is locally Lipschitz in
$(e,|\nabla U|^{m-1}\nabla U)$. Differentiating $F$ in $(v,w^{[m]})$
and using convexity gives
\[
 \mathcal XF\le-F-\frac{q-1}{m}|w|^{m-1}(v-w)\mathcal X(w^{[m]}).
\]

Write $w^{[m]}=e^{-mT}(|\nabla U|/|\nabla T|)^m(\cos\theta)^{[m]}$.
Its derivative vanishes a.e.\ on $\{\nabla U=0\}$.
By~\eqref{frame} and Young's inequality,
\begin{align*}
 |\mathcal X(w^{[m]})|
 &\le Ce^{-mT}|\nabla U|^m|\nabla T|^{-m-1}(L_T+|Z_T|)
       +C\kappa\sqrt F,\\
 \mathcal XF+\tfrac12F
 &\le Ce^{-qT}|\nabla U|^q|\nabla T|^{-q-2}(L_T^2+|Z_T|^2),
\end{align*}
after absorbing $C\kappa F$. For $q\varepsilon(p)\le1/8$,
integration by parts gives
\[
 -\int\eta^2e^{-qg}\mathcal XF
 \le\int e^{-qg}F\left(\tfrac14\eta^2+
                 \frac{C|\nabla\eta|^2}{|\nabla T|^2}\right).
\]
Absorb the first term and multiply by
$(\inf_{\operatorname{supp}\eta}|\nabla T|)^{q+2}$. Now use the ratio
bound and $|\nabla T|^qF\le Ce^{-qT}(|\nabla U|^q+|\nabla T|^q|U|^q)$
to obtain~\eqref{trans}.
\end{proof}

For $Z=J\nabla\Theta-\mathbf F$, we have $\Div Z=-\Div\mathbf F$
wherever $\Theta$ has a local lift. If the lift has constant trace
on a Lipschitz boundary, $J\nabla\Theta$ has zero normal flux there.

\begin{lemma}\label{lem:energy}
Let $B\subset\R^2$ be a disk, and let $D=B$ or $D=B\cap D_\gamma$,
where $D_\gamma=\{(x,y)\in\R^2:y>\gamma(x)\}$ for a Lipschitz
function $\gamma:\R\to\R$. Let $0\le W\in C(\overline D)$ and
$\alpha,\Lambda>0$. Suppose $\M$ is a measurable $2\times2$ matrix
field on $D$ with
\[
 |\M|\le\Lambda \qquad\text{and}\qquad \M v\cdot v\ge\alpha|v|^2
 \quad (v\in\R^2)
\]
a.e.\ in $D$, and $Z:D\cap\{W>0\}\to\R^2$ is measurable. Assume that
$W\in W^{1,2}$ and $Z\in L^2$ on every open subset of $D$ where $W$ is
bounded away from zero, and that
$W|\nabla\log W-\M Z|^2\in L^1(D\cap\{W>0\})$. Let $\omega$ be a
nonnegative Radon measure on $\overline D$ satisfying
\begin{equation}\label{eq:flux-test}
 -\int_D Z\cdot\nabla\eta\ge\int_{\overline D}\eta\,\dd\omega
\end{equation}
for every $0\le\eta\in C_c^\infty(B)$ with
$\overline D\cap\operatorname{supp}\eta\subset\{W>0\}$. Then there
exists $C=C(\alpha,\Lambda)>0$ such that for every
$\eta\in C_c^\infty(B)$, we have $\eta\sqrt W\in W^{1,2}(D)$ and
\begin{equation}\label{eq:weighted-energy}
\begin{aligned}
 &\int_{\overline D}\eta^2W\,\dd\omega
  +\int_{D\cap\{W>0\}}\eta^2W|Z|^2
  +\int_D\eta^2|\nabla\sqrt W|^2\\
 &\qquad\le C\int_D W|\nabla\eta|^2
           +C\int_{D\cap\{W>0\}}\eta^2W|\nabla\log W-\M Z|^2.
\end{aligned}
\end{equation}
\end{lemma}

\begin{proof}
For $\tau>0$ put $W_\tau=(W-\tau)_+$, $D_\tau=D\cap\{W>\tau\}$
and write $\mathbf E=\nabla\log W-\M Z$ on $\{W>0\}$.
We test~\eqref{eq:flux-test} with $\eta^2W_\tau$.
Indeed, $W\in W^{1,2}(D_{\tau/2})$ and continuity give
$W_\tau\in W^{1,2}(D)$. Even reflection in graph coordinates, when
needed, followed by mollification gives nonnegative smooth tests
converging uniformly and in $W^{1,2}(D)$, supported in $B$ and
meeting $\overline D$ only where $W>\tau/2$.

Using $\nabla W=W(\M Z+\mathbf E)$ on $D_\tau$, we obtain
\begin{align*}
 \int_{\overline D}\eta^2W_\tau\,\dd\omega
 &\le-\int_{D_\tau}\eta^2W Z\cdot(\M Z+\mathbf E)
      -2\int_{D_\tau}\eta W_\tau Z\cdot\nabla\eta\\
 &\le-\tfrac\alpha2\int_{D_\tau}\eta^2W|Z|^2
      +C\int_D W|\nabla\eta|^2+C\int_{D_\tau}\eta^2W|\mathbf E|^2.
\end{align*}
Let $\tau\downarrow0$ by monotone convergence. The resulting bound gives $L^2(D)$ convergence
of both terms on the right of
\[
 \nabla\big(\eta(\sqrt W-\sqrt\tau)_+\big)
 =(\sqrt W-\sqrt\tau)_+\nabla\eta
  +\tfrac12\eta\one_{D_\tau}\sqrt W(\M Z+\mathbf E).
\]
Thus $\eta\sqrt W\in W^{1,2}(D)$, and the same identity gives
the last term in~\eqref{eq:weighted-energy}.
\end{proof}

\begin{proposition}\label{prop:intmass}
Let $U\in W^{1,p}_{\loc}(G)$ solve~\eqref{eq:eig-loc} in an open set
$G\subset\R^2$, let $B_{7r}\Subset G$ be a disk, $C_0\ge1$, and let
$T\in C^2(B_{7r};\R)$ satisfy $\inf_{B_{7r}}(-\Delta T)>0$ and
\begin{gather*}
 |D^2T|\le C_0\inf_{B_{7r}}(-\Delta T),\qquad
 |\nabla T|\ge C_0^{-1}\inf_{B_{7r}}(-\Delta T),\qquad
 \sup_{B_{7r}}|\nabla T|\le C_0\inf_{B_{7r}}|\nabla T|.
\end{gather*}
There exist constants $M,\varepsilon,C>0$ such that if
$\inf_{B_{7r}}(-\Delta T)>M$ and
$K/\inf_{B_{7r}}|\nabla T|<\varepsilon$, then
\begin{equation}\label{intmass}
 \inf_{B_{7r}}(-\Delta T)\int_{B_r}e^{-qT}|U|^q
 \le C\int_{B_{6r}\setminus B_{2r}}e^{-qT}|U|^q.
\end{equation}
Here $M,\varepsilon,C$ depend only on $p,r,C_0$.
\end{proposition}

\begin{proof}
Set $S=\inf_{B_{7r}}(-\Delta T)$ and $\Lambda=\inf_{B_{7r}}|\nabla T|$.
With $c,C$ depending only on $p,C_0$, we have
\[
 S\le C_0\Lambda,\qquad \kappa\le\varepsilon^p,\qquad
 L_T\le C_0^2,\qquad |\Div\mathcal X|\le C/S.
\]

\emph{Energy and transport.} Extend $W=e^{qR}$ by zero on
$\{\nabla U=0\}$. Since $f,\phi$ are bounded,
\[
 ce^{-qT}|\nabla U|^q\le W\le Ce^{-qT}|\nabla U|^q.
\]
Thus $W$ is continuous on $\overline{B_{6r}}$. Where $W$ is bounded
away from zero, Lemma~\ref{lem:bel} gives $W\in W^{1,2}$ and
$Z_T\in L^2$. By~\eqref{frame} and
$|\nabla\kappa\cdot\nabla T|\le p\kappa|D^2T|$, on $\{W>0\}$ we have
\begin{align*}
 W|\nabla\log W-q\M Z_T|^2
 &\le C W+C\varepsilon^{2p}e^{-qT}|\nabla T|^2|D_U|^2,\\
 \Div Z_T
 &=-b^{-1}\Delta T+b^{-2}b'\nabla\kappa\cdot\nabla T
 \ge(c-C\varepsilon^p)S.
\end{align*}
The first bound is integrable on $B_{6r}$ and the second holds weakly,
since $\Theta$ lifts locally.

Take $\eta\in C_c^\infty(B_{4r})$ equal to one on $B_{3r}$,
with $|\nabla\eta|\le C/r$. In $B_{6r}$ write
\begin{gather*}
 I=\int_{\{W>0\}}\eta^2 W(S+|Z_T|^2),\qquad
 J_0=\int\eta^2e^{-qT}|\nabla T|^2|D_U|^2,\\
 A=r^{-2}\int_{\operatorname{supp}\nabla\eta}
 e^{-qT}(|\nabla U|^q+\Lambda^q|U|^q).
\end{gather*}
Apply Lemma~\ref{lem:energy} with $q\M$ and
$\dd\omega=cS\,\dd X/2$, and Lemma~\ref{lem:transport} with $g=0$
and ratio bound $2C_0$. For $S$ large and $\varepsilon$ small,
\[
 I\le (C/S)I+C\varepsilon^{2p}J_0+CA,\qquad J_0\le CI+CA.
\]
Substitution and absorption give $I+J_0\le CA$.

\emph{The annulus.} Cover $\operatorname{supp}\nabla\eta$ by disks
of radius $\rho=\Lambda^{-1}$ whose doubles have bounded overlap.
For $2\rho\le r$ and $2K\rho\le1$, each double lies in
$B_{6r}\setminus B_{2r}$ and $\osc_{B_{2\rho}}T\le4C_0$.
Lemma~\ref{lem:local}(3) and $q\ge p$ give
\[
 \int_{B_\rho}e^{-qT}|\nabla U|^q
 \le C\Lambda^q\int_{B_{2\rho}}e^{-qT}|U|^q.
\]
Since $S\le C_0^2|\nabla T|^2$ for $S\ge1$, \eqref{eq:recover} gives
\[
 S\Lambda^q\int_{B_r}e^{-qT}|U|^q
 \le C(I+J_0)\le CA
 \le Cr^{-2}\Lambda^q\int_{B_{6r}\setminus B_{2r}}e^{-qT}|U|^q.
\]
\end{proof}

\subsection{Nonlinear phases near a Lipschitz boundary}\label{sec:phase}

Identify $\R^2$ with $\C$ via $(x,y)\leftrightarrow x+\ii y$, and let
$\Hp=\{z\in\C:\Im z>0\}$. Let $L\ge1$, and let $\gamma_j:\R\to\R$ be
Lipschitz functions with $\Lip\gamma_j\le L$ converging locally
uniformly on $\R$ to $\gamma$. Let $\Phi_j:\Hp\to D_j:=D_{\gamma_j}$
be the unique conformal map normalized by $\Phi_j(\infty)=\infty$ and
$\Phi_j(\ii)=\ii(1+\gamma_j(0))$, and let $\Phi:\Hp\to D_\gamma$ be
the corresponding map for $D_\gamma$.

\begin{lemma}\label{lem:charts}
There exists $K_L\ge1$, such that $\Phi$ and
every $\Phi_j$ extend to $K_L$-quasiconformal homeomorphisms of $\C$,
with $\Phi_j\to\Phi$ and $\Phi_j^{-1}\to\Phi^{-1}$ locally uniformly
on $\C$. In $\Hp$, $|\arg\Phi_j'|\le\arctan L$, and $\Phi_j'$ has
finite, nonzero nontangential limits a.e.\ on $\R$. Moreover, for
every bounded interval $I\subset\R$, there exists $C_1=C_1(I,L)>0$
such that
\[
 |\Phi_j'(x+\ii y)|\le C_1 y^{1/K_L-1}
 \qquad (x\in I,\ 0<y\le1/2),
\]
and for every $1<s<\pi/(2\arctan L)$, there exists
$C_2=C_2(I,L,s)>0$ such that
\[
 \sup_{0\le y\le1/2}\|\Phi_j'(\cdot+\ii y)\|_{L^s(I)}\le C_2.
\]
The same estimates and boundary properties hold for $\Phi$.
\end{lemma}

\begin{proof}
Kenig's theorems in this normalization
\cite[Theorems~2.3 and~4.1(1), pp.~3, 6]{BY} give the homeomorphic
boundary extension, the argument bound and the a.e.\ nonzero
nontangential limits. Reflect across the graph by setting
\[
 \Phi_j(\bar z)=\overline{\Phi_j(z)}+2\ii\gamma_j(\Re\Phi_j(z))
 \qquad(z\in\Hp).
\]
The reflection is bi-Lipschitz with constants depending only on $L$.
The area formula gives locally finite Dirichlet energy on both sides
of $\R$. The traces agree, so the extension is $K_L$-quasiconformal.

\emph{Uniform normalization.} The point $\ii\gamma_j(0)$ lies one
unit from $\Phi_j(\ii)$, and its preimage lies at least one unit
from $\ii$. Quasisymmetry and the graph condition give
\[
 (1+L^2)^{-1/2}\le\dist(\Phi_j(\ii),\partial D_j)
 \le|\Phi_j(\ii)-\Phi_j(0)|\le C(L).
\]
Normalize the images of $0,\ii,\infty$ to $0,\ii,\infty$ by a
similarity. By \cite[Theorem~3.9.4 and Corollaries~3.10.3--3.10.4]{AIM},
the maps and their inverses are locally equicontinuous, with exponent
$1/K_L$. Each limit of $\Phi_j$ maps $\R$ onto $\partial D_\gamma$
and has the prescribed normalization. Both limits follow by
uniqueness on $\Hp$ and reflection.

\emph{Derivative bounds.} Cauchy's estimate on $B_{y/2}(x+\ii y)$
and the H\"older bound give $|\Phi_j'(x+\ii y)|\le C(I,L)y^{1/K_L-1}$.
For the stated $s$, the harmonic function $h=\Re((\Phi_j')^s)$
satisfies $h\ge\cos(s\arctan L)|\Phi_j'|^s>0$. The Poisson inequality
on $\{\Im z>y\}$ at $\ii$ gives
\[
 \int_I|\Phi_j'(x+\ii y)|^s\dd x
 \le C(I,L,s)h(\ii)\le C(I,L,s)4^s\qquad(0<y\le1/2),
\]
since Koebe's one-quarter theorem gives
$|\Phi_j'(\ii)|\le4\dist(\Phi_j(\ii),\partial D_j)\le4$.
Fatou's lemma gives the case $y=0$.
\end{proof}

\begin{proposition}\label{prop:phase}
Let $\varepsilon_j\ge0$ with $\varepsilon_j\to0$, let $O\subset\Hp$ be an
upper half-disk, and let $O'\subset O$ be a strictly smaller
concentric upper half-disk. Let $\mathcal P$ be holomorphic near
$\overline O$ with $\mathcal P'\ne0$ on $\overline O$,
$\Im\mathcal P'>0$ on the open diameter of $O$, and a continuous
branch of $\arg\mathcal P'$ satisfying
$|\arg\mathcal P'-\frac{\pi}{2}|<\pi-\arctan L$ on $\overline O$.

Then for every $\delta>0$, there exists $C\ge1$ such that for all
sufficiently large $j$, there is a real function
$\psi_j\in C^2(\Phi_j(O))$ satisfying
\begin{equation}\label{phasebounds}
\begin{aligned}
 &C^{-1}\le|\nabla\psi_j|\le C \quad\text{in }\Phi_j(O),\\
 &|D^2\psi_j|\le\frac{C}{\dist(\cdot,\partial D_j)}
 \quad\text{in }\Phi_j(O'),\\
 &\|\psi_j\circ\Phi_j-\Re\mathcal P\|_{L^\infty(O')}<\delta,
\end{aligned}
\end{equation}
and
\begin{equation}\label{phaseflux}
 \int_{\Phi_j(O)}
 b((\varepsilon_j/|\nabla\psi_j|)^p)^{-1}\nabla\psi_j\cdot\nabla\eta
 \ge C^{-1}\int_{\Phi_j(\partial O\cap\R)}\eta\,\dd\HH^1
\end{equation}
for every $0\le\eta\in C_c^\infty(\C)$ vanishing near
$\Phi_j(\overline{\partial O\cap\Hp})$. Here $b$ is defined in
Lemma~\ref{lem:frame}, and $C$ depends only on $p,L,\delta,O,O',\mathcal P$.
\end{proposition}

\begin{proof}
Write $\varphi_j=\Phi_j^{-1}$.
First take real analytic graphs, so $\Phi_j'$ extends across the
diameter without zeros. For $0<t<1$ we regularize the complex gradient
of $\Re(\mathcal P\circ\varphi_j)$ to control its modulus and ensure
positive outward flux.

\emph{The gradient equation.} Put
$\rho_\varepsilon(s)=b((\varepsilon/s)^p)^{-1}$ and
$A_\varepsilon(Y)=\rho_\varepsilon(|Y|)Y$. For $G=2\dz\psi\ne0$,
the equation $\Div A_\varepsilon(\nabla\psi)=0$ reads
\begin{equation}\label{grad}
 \db G=d_\varepsilon(|G|)\Re\left(\frac{\bar G}{G}\dz G\right),
 \qquad d_\varepsilon(s)=
 \frac{-s\rho_\varepsilon'(s)}{2\rho_\varepsilon(s)+s\rho_\varepsilon'(s)}.
\end{equation}
Indeed, $2\db G=\Delta\psi$ and
$\psi_{ee}=\db G+\Re((\bar G/G)\dz G)$ for $e=\nabla\psi/|G|$.

Map the unit disk $\mathbb D$ conformally onto $O$ by $F$ with
bounded $\arg F'$. Up to translation and dilation one may take
$F=(w-1)/(w+1)$, $w=\sqrt{\ii(1+z)/(1-z)}$ in the first quadrant.
Set $\Xi_j=\Phi_j\circ F$ and $\theta_j=\arg\Xi_j'$. On $\mathbb D$,
\[
 \bigl[2\dz\Re(\mathcal P\circ\varphi_j)\bigr]\circ\Xi_j
 =e^{P_j^0},\qquad P_j^0=(\log\mathcal P'-\log\Phi_j')\circ F.
\]
We keep the boundary values of $\Im P_j^0$ and seek $P$ such that
\[
 v=G\circ\Xi_j=\Gamma_t(P):=\ii t+\frac{e^P}{1-\ii t e^P},
 \qquad \Im(P-P_j^0)\in W^{1,2}_0(\mathbb D).
\]

Here $P_j^0\in W^{1,2}(\mathbb D)$ by conformal invariance. On the strip
\[
 |\Im P-\pi/2|\le\max_{\overline O}|\arg\mathcal P'-\pi/2|+\arctan L<\pi
\]
containing the range of $P_j^0$, the angle between $e^P$ and
$-\ii\R_+$ has a positive lower bound.
Thus $c_t\le|\Gamma_t|\le C_t$, $0<|\Gamma_t'|\le C_t$ and
$|\Gamma_t''/\Gamma_t'|\le C_t$. Pulling back~\eqref{grad} gives
\[
 \db P=\frac{d_{\varepsilon_j}(|v|)}2
 \left(e^{-2\ii\theta_j}\frac{\bar v}{v}\dz P+
 \frac{\overline{\Gamma_t'(P)}}{\Gamma_t'(P)}
 \frac{v}{\bar v}\overline{\dz P}\right).
\]

\emph{Existence.} If $\varepsilon_j=0$, then $d_0=0$ and $P_j=P_j^0$ suffices.
Since $\rho_\varepsilon=b(0)^{-1}+O(\varepsilon^p)$ in $C^2_{\loc}(0,\infty)$,
the coefficients and their $(P,\theta_j)$-derivatives are bounded by
$a_j=C_t\varepsilon_j^p$. Fix the coefficients at $P\in L^2(\mathbb D)$
with values in the strip. Write the unknown as $h+\ii u$ and solve for
$\nabla h$ to obtain
\[
 \nabla h=-J A\nabla u,\qquad A=A(P,\theta_j),\qquad
 |A-I|+|D_{P,\theta}A|\le Ca_j.
\]
For large $j$ solve
\[
 \Div(A\nabla u)=0,\quad u-\Im P_j^0\in W^{1,2}_0(\mathbb D),
 \qquad \int_{B_{1/2}}(h-\Re P_j^0)=0 .
\]
The maximum principle keeps $u$ in the prescribed interval.
For fixed $j$, the energy estimate for $u$, the equation for
$\nabla h$ and the mean normalization bound $h+\ii u$ in $W^{1,2}$
independently of $P$. If $P_k\to P$ in $L^2$, then
\[
 \|\nabla(u_k-u)\|_2\le C\|(A_k-A)\nabla u\|_2\longrightarrow0
\]
by boundedness and convergence in measure. Thus $\nabla h_k\to\nabla h$
in $L^2$. By Poincar\'e and Rellich, $P\mapsto h+\ii u$ is continuous
and compact in $L^2$. Apply Schauder's theorem to the convex
set of functions in a large closed $L^2$ ball taking values in the strip.
This gives a fixed point $P_j=h+\ii u$.

\emph{Control near the circle.} We need a bound independent of the
Dirichlet energy of $P_j^0$. Put $\omega=1-|x|^2$ in $\mathbb D$.
Since $\theta_j$ is bounded and harmonic, integrating
$\Delta(\theta_j^2)=2|\nabla\theta_j|^2$ against $R^2-|x|^2$ on
$B_R$ and letting $R\uparrow1$ gives
$\int_{\mathbb D}\omega|\nabla\theta_j|^2\le C$.

To remove the normal component of the coefficient error at the circle, set
\[
 d=1+x\cdot(A-I)x,\quad s=x\cdot(A-I)Jx,\qquad
 B=d^{-1}(A+sJ)-I .
\]
Then $|B|\le Ca_j$ and $B^Tx=\omega(A-I)^Tx/d$. Since
$\Div(J\nabla u)=0$ and $|\nabla h|\le C|\nabla u|$, we have
\begin{align*}
 \Delta u&=-\Div(B\nabla u)+f,\\
 f&=\nabla(d^{-1})\cdot A\nabla u+\nabla(s/d)\cdot J\nabla u,\\
 |f|&\le Ca_j(1+|\nabla u|^2+|\nabla\theta_j|^2).
\end{align*}
The product rules hold locally by the Sobolev chain rule.
Test with $\omega u$ using a cutoff $\chi_\sigma$ equal to zero
for $\omega<\sigma$ and one for $\omega>2\sigma$.
The cutoff error vanishes as $\sigma\downarrow0$ since
$\omega|\nabla\chi_\sigma|\le C$ and $\nabla u\in L^2$ for fixed $j$.
Using $|u|\le C$, $|B^T\nabla\omega|\le Ca_j\omega$ and integrating
$\nabla(u^2)\cdot\nabla\omega$ by parts gives
\[
 (1-Ca_j)\int_{\mathbb D}\omega|\nabla u|^2\le C .
\]

For $\zeta\in C^2(\overline{\mathbb D})$ vanishing on the circle,
$|\zeta|\le C_\zeta\omega$ and $|B^T\nabla\zeta|\le C_\zeta a_j\omega$,
since the tangential derivative vanishes there. Thus
\[
 \left|\int_{\mathbb D}(u-\Im P_j^0)\Delta\zeta\right|
 =\left|\int_{\mathbb D}(B\nabla u\cdot\nabla\zeta+f\zeta)\right|
 \le C_\zeta a_j .
\]
As $\Delta\zeta$ ranges over $C_c^\infty(\mathbb D)$, this determines
the imaginary part of each local limit. Local compactness, the
equation for $\nabla h$ and the prescribed mean of $h$ give
\[
 P_j\longrightarrow(\log\mathcal P'-\log\Phi')\circ F
 \quad\text{in }L^2_{\loc}(\mathbb D).
\]

\emph{Flux and regularity.} By conformal invariance,
$G_j=\Gamma_t(P_j)\circ(\Phi_j\circ F)^{-1}\in W^{1,2}(\Phi_j(O))$.
Since $\db G_j$ is real by~\eqref{grad}, $G_j=2\dz\psi_{j,t}$
for a real potential with $c_t\le|\nabla\psi_{j,t}|\le C_t$.
Normalize $\psi_{j,t}\circ\Phi_j$ to agree with $\Re\mathcal P$
at a fixed point of $O'$. On the diameter let
$\tau=\Phi_j'/\Re\Phi_j'$ and $w=\exp((\tr P_j)\circ F^{-1})$.
Since $\Im\tr P_j=\Im\tr P_j^0$, $\tau w\in(0,\infty)\mathcal P'$. Hence
\[
 |\tau|(\partial_{\nu_{\rm out}}\psi_{j,t})\circ\Phi_j
 =t+\frac{\Im(\tau w)+t|w|^2}{|1-\ii tw|^2}\ge t.
\]
As $|\tau|\le\sqrt{1+L^2}$ and $\rho_{\varepsilon_j}\ge c_p$ on
$[c_t,C_t]$, integration by parts gives~\eqref{phaseflux}.

Each derivative of $\psi_{j,t}$ solves the divergence equation
with matrix $DA_{\varepsilon_j}(\nabla\psi_{j,t})$. On the indicated
annulus $DA_{\varepsilon_j}$ is uniformly elliptic and bounded in $C^1$.
On rescaled interior disks \cite[Theorem~8.24 and Corollary~8.36,
pp.~202, 212]{GT} give first $C^\alpha$ and then $C^{1,\alpha}$
bounds for the gradient. Lemma~\ref{lem:charts} separates $\Phi_j(O')$
uniformly from the image of the semicircle. Hence
\[
 |D^2\psi_{j,t}(X)|\le\frac{C_t}{\dist(X,\partial\Phi_j(O))}
 \le\frac{C_t'}{\dist(X,\partial D_j)}\qquad(X\in\Phi_j(O')).
\]

\emph{Approximation.} For fixed $t$ the preceding convergence gives
locally in $L^2(O)$
\[
 2\dz(\psi_{j,t}\circ\Phi_j)\longrightarrow
 \ii t\Phi'+\frac{\mathcal P'}{1-\ii t\mathcal P'/\Phi'} .
\]
Lemma~\ref{lem:charts} bounds the left side by $C_t(1+y^{1/K_L-1})$.
Join nearby points in $\overline{O'}$ by vertical segments and a
horizontal segment at the larger height plus their separation.
Integration gives a uniform $1/K_L$-H\"older bound for fixed $t$.
The limiting gradient is bounded by $C(1+|\Phi'|)$ uniformly in $t$
by angular separation and tends locally uniformly to $\mathcal P'$.
The same modulus of continuity and the normalization give
\begin{equation}\label{phaselim}
 \lim_{t\downarrow0}\limsup_{j\to\infty}
 \|\psi_{j,t}\circ\Phi_j-\Re\mathcal P\|_{L^\infty(O')}=0 .
\end{equation}
The choice of $t$ is uniform in the graph, since $|\Phi'|$ is bounded
below on compact subsets by the normalized compactness in
Lemma~\ref{lem:charts}.

\emph{Lipschitz graphs.} For fixed $j,t$, approximate $\gamma_j$ by
Gaussian convolution. This preserves the Lipschitz bound.
By Lemma~\ref{lem:charts} and the estimates above, a subsequence
converges in $C^2_{\loc}$ on $\Phi_j(O)$, and the pullbacks converge
uniformly on $\overline{O'}$. In~\eqref{phaseflux} the volume
integral converges by dominated convergence. The boundary integral
is lower semicontinuous by uniform convergence of the parametrized
arcs and nonnegativity of the test function. Thus the limit satisfies~\eqref{phaseflux}.

For fixed $t$ approximate the graphs and pullbacks within $1/j$
in the uniform norm. The graphs still converge to $\gamma$,
so~\eqref{phaselim} holds for the original graphs. Choose $t$ so that
the limsup is below $\delta$. Then $\psi_j:=\psi_{j,t}$ satisfies
\eqref{phasebounds} and~\eqref{phaseflux} for large $j$.
\end{proof}

\subsection{The boundary correction}\label{sec:mass}

Let $S_j\to\infty$ and $K_j\ge0$ with $\varepsilon_j=K_j/S_j\to0$, and fix
phases $\psi_j$ from Proposition~\ref{prop:phase} (for a fixed
$\delta>0$). Fix a disk center on the image under $\Phi$ of the open
diameter of $O'$. By Lemma~\ref{lem:charts}, we can choose
$r_0,d>0$ and a bounded open interval $I_0\subset\R$ such that for
all sufficiently large $j$,
\[
 B_{7r_0}\cap D_j\subset\mathcal U_j:=\mathcal U_{\gamma_j}(I_0,d)
 \subset\Phi_j(O'),
\]
with $B_{7r_0}\cap D_j$ staying at a uniform positive distance from
the top and vertical sides of $\mathcal U_j$.

\begin{proposition}\label{prop:wallmass}
There exist $C,N>0$ such that the following holds for all sufficiently large $j$. Let $U$ be a weak solution of~\eqref{eq:eig-loc} in $\mathcal U_j$ with $K=K_j$. Assume that $U$ is locally $W^{1,p}$ up to $\partial\mathcal U_j\cap\partial D_j$ and has zero trace there. Then
\begin{equation}\label{wallmass}
 \int_{B_{r_0}\cap D_j}e^{-qS_j\psi_j}|U|^q
 \le C S_j^N\int_{(B_{6r_0}\setminus B_{2r_0})\cap D_j}
 e^{-qS_j\psi_j}|U|^q,
\end{equation}
where $q=2\max\{1,p-1\}$. Here $C,N$ are independent of $j$ and $U$.
\end{proposition}

In the proof of Proposition~\ref{prop:wallmass}, fix a sufficiently large $j$ and assume $U\not\equiv0$. Write
\[
 (S,K,\psi,\mathcal U)=(S_j,K_j,\psi_j,\mathcal U_j)
\]
and set
\[
 \varepsilon=K/S,\quad r(x,y)=y-\gamma_j(x),\quad
 \Gamma=\partial\mathcal U\cap\partial D_j.
\]
Here all height ranges and unmarked area integrals are restricted to $\mathcal U$.

The boundary term in Lemma~\ref{lem:energy} comes from~\eqref{phaseflux}.
For the interior term, fix $\beta\ge1$ and choose $H_*>2$ large
enough in terms of $\beta$. For large $j$, $\varepsilon$ is small,
$H_*/S\le d/2$ and $\beta\varepsilon^p\le1$. Set
\[
 D_0(z)=\log\Im\Phi_j^{-1}\!\left(z+\ii\frac{H_*}{S}\right),\qquad
 T=S\psi+\beta D_0,
\]
and, with $b$ as in Lemma~\ref{lem:frame},
\[
 \mathbf F
 =S\,b((\varepsilon/|\nabla\psi|)^p)^{-1}\nabla\psi
  +\beta b(0)^{-1}\nabla D_0.
\]
Since $(r+H_*/S)/\sqrt{1+L^2}\le\dist(z+\ii H_*/S,\partial D_j)
\le r+H_*/S$, conformal distortion
\cite[Theorems~2.10.5 and~2.10.7, pp.~44--45]{AIM} and vertical
integration from $r=d/2$ (where Lemma~\ref{lem:charts} bounds $D_0$)
give
\[
 c\le(r+H_*/S)|\nabla D_0|\le C,\qquad
 (r+H_*/S)^2|D^2D_0|\le C,\qquad
 |D_0|\le C\bigl(1+|\log(r+H_*/S)|\bigr).
\]
In particular, $|T-S\psi|\le C\beta(1+|\log(r+H_*/S)|)$, and
$\beta|\nabla D_0|\le C(\beta/H_*)S$ up to $\Gamma$, so
$cS\le|\nabla T|\le CS$ by~\eqref{phasebounds}. Since $e^{D_0}$ is
positive and harmonic, $-\Delta D_0=|\nabla D_0|^2$. For any
$0\le\eta\in C_c^\infty(\C)$ with
$\operatorname{supp}\eta\cap\overline D_j\subset\mathcal U\cup\Gamma$,
integrating the $D_0$ term by parts yields the interior term
$\beta b(0)^{-1}\int_{\mathcal U}\eta|\nabla D_0|^2$ plus a boundary
error of at most $C(\beta/H_*)S\int_\Gamma\eta\,\dd\HH^1$. Combined
with~\eqref{phaseflux}, for $H_*/\beta$ sufficiently large we obtain
\begin{equation}\label{Dineq}
 \int_{\mathcal U}\mathbf F\cdot\nabla\eta
 \ge c\beta\int_{\mathcal U}\frac{\eta}{(r+H_*/S)^2}
     +cS\int_\Gamma\eta\,\dd\HH^1.
\end{equation}
For $T=S\psi+\beta D_0$ we write, as in Section~\ref{sec:intmass},
\[
 e=\frac{\nabla T}{|\nabla T|},\qquad
 L_T=\frac{|D^2T|}{|\nabla T|},\qquad
 D_U=(|\nabla T|U)^{[m]}-(\partial_eU)^{[m]}.
\]
Since $\beta\nabla D_0=S(\nabla T/S-\nabla\psi)$ and
$\kappa=(K/|\nabla T|)^p$, we have
\[
 \mathbf F-b(\kappa)^{-1}\nabla T
 =S\bigl[g_\varepsilon(\nabla\psi)-g_\varepsilon(\nabla T/S)\bigr],
 \qquad
 g_\varepsilon(Y):=\bigl(b((\varepsilon/|Y|)^p)^{-1}-b(0)^{-1}\bigr)Y.
\]
Because $|\nabla T/S-\nabla\psi|\le C\beta/H_*$ is small, the segment
joining $\nabla\psi$ and $\nabla T/S$ lies in a fixed annulus where
$|Dg_\varepsilon|\le C\varepsilon^p$. The mean value theorem
and~\eqref{phasebounds} yield, for $Sr\ge H_*$,
\begin{equation}\label{fluxcomp}
 \bigl|\mathbf F-b(\kappa)^{-1}\nabla T\bigr|
 \le C\beta\varepsilon^p|\nabla D_0|\le\frac{C}{r},\qquad
 L_T\le C\left(\frac{1}{r}+\frac{\beta}{S(r+H_*/S)^2}\right)
 \le\frac{C}{r}.
\end{equation}

\begin{lemma}\label{lem:pair}
There exists $V\in C(\mathcal U;\C)$ with the following properties.
\begin{enumerate}
\item[(i)] For any local branch of $\arg V$, we have a.e.\ on
$\{V\ne0\}$
\begin{equation}\label{pair:eq}
 \nabla|V|^2=q|V|^2(\M Z+\mathbf E),\qquad Z:=-J\nabla\arg V-\mathbf F,
\end{equation}
for some vector field $\mathbf E$ on $\{V\ne0\}$ and a measurable
matrix field $\M$ on $\mathcal U$ satisfying $|\M|\le C$ and
$\M\xi\cdot\xi\ge c|\xi|^2$.

\item[(ii)] There is a real function $\mathcal C_0\in C(\mathcal U)\cap W^{1,2}_{\loc}(\mathcal U)$ with the following bounds. For $z\in\mathcal U'=\mathcal U_{\gamma_j}(I',d')$, where $I'\Subset I_0$ and $0<d'<d$, put $r=r(z)$. Then
\begin{equation}\label{pair}
\begin{gathered}
 \osc_{B_{cr}(z)}\mathcal C_0\le C_{H_*},\\
 |\mathcal C_0(z)|\le C_{H_*}(1+|\log r|).
\end{gathered}
\end{equation}

\item[(iii)] With $\mathcal C_0$ as in~\eqref{pair}, we have
\begin{align*}
 e^{q(T+\mathcal C_0)}|V|^2
 &\le C\bigl(|\nabla U|^q+|SU|^q\bigr) &&(Sr<2),\\
 c|\nabla U|^q\le e^{q(T+\mathcal C_0)}|V|^2
 &\le C|\nabla U|^q &&(Sr\ge2).
\end{align*}
For $Z_T$ as in Lemma~\ref{lem:frame} and every
$\varphi\in W^{1,2}_0(\mathcal U\cap\{Sr>2H_*\})$,
\[
 \int_{\{Sr>2H_*,\,\nabla U\ne0\}}\varphi^2|Z-Z_T|^2
 \le C_{H_*}\int_{\{Sr>2H_*\}}|\nabla\varphi|^2.
\]
Moreover, on $\{V\ne0\}$,
\begin{equation}\label{rough}
 |V|^2|\mathbf E|^2\le
 \begin{cases}
  0, & Sr<1,\\
  C\varepsilon^{2p}S^2\bigl(|V|^2+e^{-q(T+\mathcal C_0)}|SU|^q\bigr),
     & 1\le Sr<2H_*,\\
  C|V|^2/r^2+C\varepsilon^{2p}S^2 e^{-q(T+\mathcal C_0)}|D_U|^2,
     & Sr\ge2H_*.
 \end{cases}
\end{equation}

\item[(iv)] $V$ extends continuously to $\Gamma\cap B_{7r_0}$, where
it is real and has only isolated zeros. Wherever $V\ne0$, it is
locally $W^{1,2}$ up to $\Gamma\cap B_{7r_0}$.
\end{enumerate}
All constants are independent of $\beta,j,U$. The constants $c,C$
are also independent of $H_*$. In~\eqref{pair}, $c,C_{H_*}$ may
depend on $\mathcal U'$.
\end{lemma}

\begin{proof}
\emph{Step 1. Joining the two gradients.}
Since $6K/S\to0$, apply Lemma~\ref{lem:wallfactor} at height $6/S$.
On $\mathcal U_{\gamma_j}(I_0,3/S)$ this gives
\[
 H=|\nabla U|^{m-1}(U_x-\ii U_y),\qquad
 \W=H-v(SU/6)^{[m]},\qquad
 |\W-H|\le C\varepsilon^p|SU|^m.
\]
We use the same $\chi$ in~\eqref{rep} on all smaller bands.

Choose a smooth cutoff $0\le\chi_0\le1$ equal to one on
$(-\infty,1]$ and zero on $[2,\infty)$. Set
\[
 \widehat H=H+\chi_0(Sr)(\W-H),\qquad
 \chi_1=1-\chi_0(Sr/H_*).
\]
Extend the cutoff term by zero. Then $\widehat H=\W$ for $Sr\le1$
and $\widehat H=H$ for $Sr\ge2$.

Where $\widehat H\ne0$, write $\log\widehat H=mu_1-\ii u_2$ locally.
For $\chi_1>0$ we have $Sr>H_*>2$, so $\widehat H=H$.
There set $s=|\nabla T|U/|\nabla U|$ and $\theta=u_2-\arg\nabla T$.
As in Lemma~\ref{lem:frame}, put
\[
 R=u_1-T+\chi_1\bigl(f(\theta,\kappa)+\phi(s,\kappa)\bigr),\qquad
 \Theta=u_2+\chi_1 F_0(\theta,\kappa),
\]
with zero corrections where $\chi_1=0$. Write
\[
 \nabla R=\M(J\nabla\Theta-\mathbf F)+\mathbf E_b+\mathbf E,
 \qquad \mathbf E_b=0\quad\text{for }Sr\ge2H_*.
\]

\smallskip\noindent
\emph{For $Sr<1$}, \eqref{rep} gives on each smaller horizontal interval
\[
 \widehat H=\W=-\ii e^G(F\circ\chi),\qquad G=\sigma+\A\circ\chi.
\]
Here $F$ is the holomorphic factor. Set
\[
 a_*=\tfrac1m\Re G-T,\qquad b_*=\tfrac\pi2-\Im G,\qquad
 \M=\frac{(D\chi)^TD\chi}{m\det D\chi}.
\]

Quasiconformality gives the bounds on $\M$. The Cauchy--Riemann
identity $\nabla\Re(Q\circ\chi)=-m\M J\nabla\Im(Q\circ\chi)$
for $Q=\log F$ and $Q=\A$ gives $\mathbf E=0$ and
\[
 \mathbf E_b=\nabla a_*-\M J\nabla b_*+\M\mathbf F
 =\tfrac1m\nabla\Re\sigma+\M J\nabla\Im\sigma-\nabla T+\M\mathbf F .
\]
The last expression defines $\mathbf E_b$ throughout the lower layer,
including the zeros, independently of the local choice of $\A,F$.

\smallskip\noindent
\emph{For $1\le Sr<2H_*$}, the product rule, \eqref{bel} and~\eqref{corr} give
\[
 |\LL_{\mu,\nu}\widehat H|
 \le C\varepsilon^p S\bigl(|\widehat H|+|SU|^m\bigr),
\]
since $|\nabla(\chi_0(Sr))|\le CS$ and
$K^p|\nabla U|^{m-p+1}|U|^{p-1}\le\varepsilon^p S(|H|+|SU|^m)$.
With $\mathsf N w=\mu\bar w+\nu(\overline{\widehat H}/\widehat H)w$,
\[
 m(I-\mathsf N)\nabla u_1=(I+\mathsf N)J\nabla u_2+
             2\LL_{\mu,\nu}\widehat H/\widehat H .
\]
Put $\M_0=m^{-1}(I-\mathsf N)^{-1}(I+\mathsf N)$. For $x=(I-\mathsf N)y$,
\[
 m\M_0x\cdot x=|y|^2-|\mathsf Ny|^2\ge c|x|^2,\qquad
 \|\mathsf N\|\le |p-2|/p<1.
\]
On $\{\chi_1>0\}$, differentiation using
$|\nabla\chi_1|+\chi_1 L_T\le CS$ gives
\begin{align*}
 \nabla R&=(1-\chi_1 s\phi_s)\nabla u_1
              +\chi_1 f_\theta\nabla u_2+O(S),\\
 \nabla\Theta&=(1+\chi_1\partial_\theta F_0)\nabla u_2+O(S).
\end{align*}
Thus take
\[
 \M=\frac{(1-\chi_1 s\phi_s)\M_0-\chi_1 f_\theta J}
              {1+\chi_1\partial_\theta F_0}.
\]
Both scalar factors lie in $[c,C]$ by Lemma~\ref{lem:frame},
and $J$ is skew-symmetric. Where $\chi_1=0$, take $\M=\M_0$.

Including the $O(S)$ terms and $\M\mathbf F$ in $\mathbf E_b$ leaves
$|\widehat H||\mathbf E|\le C|\LL_{\mu,\nu}\widehat H|$.

\smallskip\noindent
\emph{For $Sr\ge2H_*$}, use $\M$ from Lemma~\ref{lem:frame}.
By~\eqref{frame} and~\eqref{fluxcomp},
\[
 |\mathbf E|\le C/r+C\varepsilon^p S|\nabla U|^{-m}|D_U|.
\]
At zeros of $\widehat H$ with $Sr\ge1$ set $\M=I$, $\mathbf E_b=0$.
Since $|\mathbf F|+|\nabla T|\le CS$, \eqref{wall:grad} gives, for
some $t>2$ and every disk $B_{1/S}$,
\[
 S^{2/t-1}\|\mathbf E_b\|_{L^t(B_{1/S}\cap\mathcal U)}\le C.
\]

\emph{Step 2. Removing the boundary error.}
Replacing $(R,\Theta)$ by $(R-\mathcal C_0,\Theta-b_0)$ cancels
$\mathbf E_b$ provided
\[
 \nabla\mathcal C_0=\M J\nabla b_0+\mathbf E_b.
\]
Take $\zeta\in C_c^\infty(I_0)$ equal to one near the $x$-projection
of $B_{7r_0}\cap D_j$. Use $b_*$ from Step~1 on an interval
containing $\operatorname{supp}\zeta$.

With $A=J^T\M J$ solve on $\mathcal U_\tau=\mathcal U\cap\{r>\tau\}$,
$0<\tau<1/(2S)$,
\[
 \Div(A\nabla b_\tau+J^T\mathbf E_b)=0,\qquad
 b_\tau=\zeta(x)\chi_0(2Sr)b_*\quad\text{on }\partial\mathcal U_\tau .
\]
Since $|\Im\A|\le\theta_*$, the boundary data extend to
$W^{1,2}(\mathcal U_\tau)$ with $L^\infty$ norm uniform in $\tau$.
Lax--Milgram and simple connectivity give $b_\tau$ and a potential
$\mathcal C_\tau$, zero at a fixed interior point, with
\[
 \nabla\mathcal C_\tau=\M J\nabla b_\tau+\mathbf E_b .
\]

\smallskip\noindent
\emph{Local estimate.}
If $u,v\in W^{1,2}(B_\rho)$,
$\Div(A\nabla u+g)=0$ and $|\nabla v|\le C(|\nabla u|+|g|)$ with $g\in L^t$,
then for some $\alpha>0$,
\[
 \|\nabla u\|_{2,B_{c\rho}}+\rho^\alpha
 \bigl([u]_{\alpha,B_{c\rho}}+[v]_{\alpha,B_{c\rho}}\bigr)
 \le C\bigl(\rho^{-1}\|u\|_{2,B_\rho}+\rho^{1-2/t}\|g\|_{t,B_\rho}\bigr).
\]
Indeed, for $B_{2s}\subset B_\rho$ test with $\eta^2(u-\bar u)$,
where $\eta$ is a cutoff for $B_s$ in $B_{2s}$ and $\bar u$ is the mean
on $B_{2s}\setminus B_s$. Poincar\'e on this annulus gives, for some $0<\lambda<1$,
\[
 \int_{B_s}|\nabla u|^2
 \le\lambda\int_{B_{2s}}|\nabla u|^2
 +Cs^{2-4/t}\|g\|_{t,B_\rho}^2.
\]
Iteration from the Caccioppoli bound at scale $\rho$ gives energy decay
of order $s^{2\alpha}$ for $0<2\alpha<\min\{2-4/t,-\log_2\lambda\}$.
Apply Morrey's lemma to both functions. For disks cut by $\partial\mathcal U_\tau$
with zero trace of $u$ there, shear to a rectangle and reflect $u$
oddly and $v$ evenly. For each reflection $P$, extend the transformed coefficients and
source by $PAP^T,-Pg$, respectively.

\smallskip\noindent
\emph{Uniform bounds.}
Let $w$ solve the equation for $b_\tau$ with zero boundary data.
Since $|b_*|\le C$ and $\mathbf E_b=0$ for $Sr>2H_*$, the maximum
principle gives $\|b_\tau-w\|_\infty\le C$ and a maximum of $|w|$
in $Sr\le2H_*$. Center a disk of radius $NH_*/S$ on $r=\tau$
vertically below a maximizing point. Since $w=0$ at the center, the local
estimate and the $L^t$ bound on disks of radius $1/S$ give, for fixed
large $N$ and sufficiently large $j$,
\[
 \|w\|_\infty\le CN^{-\alpha}\|w\|_\infty+C_{N,H_*}.
\]
Fixing $N$ so that $CN^{-\alpha}\le1/2$ gives $\|b_\tau\|_\infty\le C_{H_*}$.

For $z\in\mathcal U'$ and $\tau<r(z)/2$, take $\rho=c'r(z)$ with
$B_\rho(z)\Subset\mathcal U_\tau$. If this disk meets
$\operatorname{supp}\mathbf E_b$, then $Sr(z)\le CH_*$.
The local estimate for $b_\tau,\mathcal C_\tau$ and summation along
overlapping disks at dyadic heights from the normalization point give
\[
 \osc_{B_{cr}(z)}\mathcal C_\tau\le C_{H_*},\qquad
 |\mathcal C_\tau(z)|\le C_{H_*}(1+|\log r|).
\]
Here $c,C_{H_*}$ may also depend on $\mathcal U'$. As $\tau\downarrow0$,
a subsequence converges locally uniformly and weakly in $W^{1,2}_{\loc}$ to
$b_0,\mathcal C_0$ satisfying the required identity and~\eqref{pair}.

\emph{Step 3. The corrected function.}
Off $\{\widehat H=0\}$ put
\[
 V=e^{m(R-\mathcal C_0)-\ii(\Theta-b_0)}
  =\widehat H\,e^{m[\chi_1(f+\phi)-T-\mathcal C_0]+\ii(b_0-\chi_1F_0)}.
\]

Periodicity makes $V$ single-valued. The exponential factor is locally
bounded, so $V$ extends continuously by zero. Off the zeros the
Sobolev chain rule and $q=2m$ give
\[
 Z=J\nabla(\Theta-b_0)-\mathbf F,\qquad
 \frac{\nabla|V|^2}{q|V|^2}=\nabla R-\nabla\mathcal C_0=\M Z+\mathbf E .
\]
Boundedness of $f,\phi$ gives
\[
 c|\widehat H|^2\le e^{q(T+\mathcal C_0)}|V|^2\le C|\widehat H|^2.
\]
Step~1 now gives the bounds on $|V|^2$ and~\eqref{rough} with $c,C$
independent of $H_*$.

For $Sr>2H_*$, $\Div(A\nabla b_0)=0$ and~\eqref{fluxcomp} yields
$|Z-Z_T|\le|\nabla b_0|+C/r$ where $\nabla U\ne0$.
For smooth $\varphi$ compactly supported in this upper region, testing
with $b_0\varphi^2$ and integrating by parts in $y$ give
\[
 \int\varphi^2|\nabla b_0|^2\le C_{H_*}\int|\nabla\varphi|^2,\qquad
 \int\frac{\varphi^2}{r^2}=2\int\frac{\varphi\,\partial_y\varphi}{r}
 \le4\int|\partial_y\varphi|^2.
\]
Density and Fatou's lemma give the comparison in~(iii).

\emph{Step 4. Boundary values.}
Where $\zeta=1$ and $\tau<r<1/S$, the definition of $\mathbf E_b$ gives
\[
 \nabla(\mathcal C_\tau-a_*)=\M\bigl(J\nabla(b_\tau-b_*)+\mathbf F\bigr),
 \qquad (b_\tau-b_*)|_{r=\tau}=0.
\]
Apply Step~2 to $u=b_\tau-b_*$, $v=\mathcal C_\tau-a_*$ and
$g=J^T\M\mathbf F$ on disks of radius $c_L/S$ centered on $r=\tau$ near $B_{7r_0}$.
Since $|u|\le C_{H_*}$ and $|g|\le CS$, we obtain
\[
 \|\nabla u\|_2+\|\nabla v\|_2+S^{-\alpha}([u]_\alpha+[v]_\alpha)
 \le C_{H_*}
\]
on smaller disks intersected with $\mathcal U_\tau$. The interior convergence fixes the additive
constant of $v$. Thus both limiting differences are continuous
and locally $W^{1,2}$ up to
$\Gamma\cap B_{7r_0}$, with $|b_0-b_*|\le C_{H_*}(Sr)^\alpha$ near
the graph. By~\eqref{rep},
\[
 V=e^{-m(\mathcal C_0-a_*)+\ii(b_0-b_*)}(F\circ\chi).
\]
Quasiconformality gives $F\circ\chi\in W^{1,2}_{\loc}$ across the graph.
There $F\circ\chi$ is real with isolated zeros by holomorphy and
injectivity of $\chi$. Indeed, $F\equiv0$ would imply $U\equiv0$
by the last argument of Lemma~\ref{lem:wallfactor}.
\end{proof}

\subsection{Boundary energy and mass estimates}\label{sec:wallenergy}

Let $V,Z,\mathbf E,\M,\mathcal C_0$ be given by Lemma~\ref{lem:pair},
extending $Z$ and $\mathbf E$ by zero on $\{V=0\}$. Put
$\mathcal R=\overline B_{6r_0}\setminus B_{2r_0}$.
In this subsection unmarked area integrals and height ranges
are restricted to $B_{6r_0}\cap D_j$.
Fix $0\le\eta\le1$ in $C_c^\infty(B_{5r_0})$ with $\eta=1$ on
$B_{3r_0}$ and $|\nabla\eta|\le C/r_0$. Then
$\operatorname{supp}\nabla\eta\Subset\mathcal R^\circ$. Set
\[
 I=\int\eta^2|V|^2\left(\frac{\beta}{(r+H_*/S)^2}+|Z|^2\right)
   +S\int_\Gamma\eta^2|V|^2\,\dd\HH^1,
 \qquad
 J_0=\int\eta^2|V|^2|\mathbf E|^2.
\]

\begin{lemma}\label{lem:signed}
Fix $\beta,H_*$. For every closed subannulus
$\mathcal R'\Subset\mathcal R^\circ$ and all sufficiently large
$j$ depending on $\mathcal R'$, we have
\begin{equation}\label{signed:ann}
 \int_{\mathcal R'\cap D_j}|V|^2
 \le C_{\beta,H_*}S^N
 \int_{\mathcal R\cap D_j}e^{-qS\psi}|U|^q.
\end{equation}
Moreover, $\eta|V|\in W^{1,2}(B_{6r_0}\cap D_j)$ and
\begin{equation}\label{I}
\begin{aligned}
 I+\int_{B_{6r_0}\cap D_j}\eta^2\bigl|\nabla|V|\bigr|^2
 \le{}& CJ_0 +C_{\beta,H_*}S^N
 \int_{\mathcal R\cap D_j}e^{-qS\psi}|U|^q.
\end{aligned}
\end{equation}
Here $C$ is independent of $\beta,H_*,j,U$, while $C_{\beta,H_*}$
and $N$ are independent of $j,U,\mathcal R'$.
\end{lemma}

\begin{proof}
\emph{The flux.} We apply Lemma~\ref{lem:energy} to $W=|V|^2$ on
$B_{6r_0}\cap D_j$, with matrix $q\M$. Where $V\ne0$, a local
argument of $V$ has constant trace on each sufficiently small boundary
arc, since $V$ is real there. Subtract this constant and extend by
zero across the graph. The extension is locally $W^{1,2}$ and its
rotated gradient has zero divergence. A partition of unity and
\eqref{Dineq} give~\eqref{eq:flux-test} with
\[
 \dd\omega=\frac{c\beta}{(r+H_*/S)^2}\dd X+
 cS\,\dd\HH^1\!\lfloor_\Gamma .
\]
By~\eqref{rough}, $|V|^2|\mathbf E|^2$ vanishes for $Sr<1$ and
is integrable elsewhere for fixed $j$. Lemma~\ref{lem:pair}(iv)
gives the remaining regularity. Hence $\eta|V|\in W^{1,2}(B_{6r_0}\cap D_j)$
and~\eqref{pair:eq} gives
\[
 I+\int_{B_{6r_0}\cap D_j}\eta^2\bigl|\nabla|V|\bigr|^2
 \le CJ_0+C\int_{D_j\cap\operatorname{supp}\nabla\eta}|V|^2.
\]
It remains to prove~\eqref{signed:ann}.

\emph{Patches meeting the graph.}
Let $Q$ be the shear of a square of side $c_L/S$ based on the real
axis and $Q'$ the half-sized patch with the same bottom midpoint
$X_c$. Take $c_L$ small so that a disk about $X_c$ containing
$\overline Q$ lies in $\{Sr<1\}$. We use patches in the annulus.
Here $\mathbf E=0$, so on $\{V\ne0\}$,
\[
 \nabla|V|^{2s}=qs|V|^{2s}\M Z\qquad(0<s<1).
\]
Apply Lemma~\ref{lem:energy} on the disk intersected with $D_j$ to
$|V|^{2s}$ with matrix $qs\M$. Use a smooth cutoff $\xi$ equal to
one on $Q'$, vanishing near the top and sides of $Q$, with
$|\nabla\xi|\le C_L S$. Planar Sobolev embedding on the rescaled patch
then gives
\[
 \int_Q|\nabla(\xi |V|^s)|^2\le C_s S^2\int_Q|V|^{2s},
 \qquad
 \left(\fint_{Q'}|V|^2\right)^s\le C_s\fint_Q|V|^{2s}.
\]

At $X\in Q$, Lemma~\ref{lem:local}(3) on $B_{c r(X)}(X)$ bounds
$|\nabla U(X)|$ by $C/r(X)$ times the local supremum of $|U|$.
By~\eqref{pair}, Lemma~\ref{lem:pair}(iii) and the bound on $D_0$,
for some $N_1=N_1(\beta,H_*)$,
\[
 |V(X)|^2\le C_{\beta,H_*}r(X)^{-N_1}e^{-qS\psi(X_c)}
 \sup_{B_{C/S}(X_c)\cap D_j}|U|^q .
\]
Here $S\psi$ has bounded oscillation on the enlarged patch.
Choose $sN_1<1$, so $\fint_Q r^{-sN_1}\le C_s S^{sN_1}$.
The preceding two displays and Lemma~\ref{lem:local}(1), with
$q\ge p$ and $CK/S\le1$, yield
\[
 \int_{Q'}|V|^2\le C_{\beta,H_*}S^{N_1}
 \int_{B_{C'/S}(X_c)\cap D_j}e^{-qS\psi}|U|^q .
\]

\emph{Interior disks.} When $Sr\ge c_L/2$, the bounds on $D_0$
and $\mathcal C_0$ give
\[
 e^{-q(T+\mathcal C_0)}\le C_{\beta,H_*}S^N e^{-qS\psi}.
\]
On disks of radius $c_L'/S$ with doubles in $D_j$,
Lemmas~\ref{lem:local}(3) and~\ref{lem:pair}(iii) now give the same
integral estimate, increasing $N$ if needed. Cover $\mathcal R'\cap D_j$
by these disks and the patches $Q'$ with bounded overlap of their
enlargements. For large $j$ all enlargements lie in $\mathcal R$.
This proves~\eqref{signed:ann} and hence~\eqref{I} on choosing
$\mathcal R'$ to contain $\operatorname{supp}\nabla\eta$.
\end{proof}

\begin{proof}[Proof of Proposition~\ref{prop:wallmass}]
Write
\[
 A=\int_{\mathcal R\cap D_j}e^{-qS\psi}|U|^q.
\]
In $CS^N A$, $C$ and $N$ may increase and depend on the fixed
parameters, but are independent of $j,U$.

On $B_{7r_0}\cap D_j$ freeze the weight below $r=1/S$ by setting
\[
 w_0(x,y)=e^{-q(T+\mathcal C_0)(x,\max\{y,\gamma_j(x)+1/S\})}.
\]
For $Sr\ge1$, \eqref{pair} and the bound on $D_0$ give
$|\beta D_0|+|\mathcal C_0|\le C_{\beta,H_*}(1+\log S)$
on a fixed smaller band. Below $r=1/S$, $S\psi$ varies by at most
$C$ along each vertical segment by~\eqref{phasebounds}.
Thus for some $C,N>0$ depending on $\beta,H_*$ but independent of $j,U$,
\begin{equation}\label{wall:weight}
 C^{-1}S^{-N}e^{-qS\psi}\le w_0\le CS^N e^{-qS\psi}
 \qquad\text{on }B_{7r_0}\cap D_j.
\end{equation}

\emph{Step 1. Mass in the thin strip.} We claim that
\begin{equation}\label{band}
 S^{q+2}\int_{B_{6r_0}\cap D_j\cap\{0<Sr<3H_*\}}\eta^2w_0|U|^q
 \le C_{H_*}I+C_{\beta,H_*}S^N A .
\end{equation}
We only use gradients where $Sr>3$, so that $|V|^2$ controls
$w_0|\nabla U|^q$. For $x_i=i/S$, $i\in\mathbb Z$, write
\[
 Q_s(a,b)=\{(x,y)\in D_j: S|x-x_i|<s,\ a<Sr<b\}.
\]
For every $\tau>0$ and all large $j$, on the cells meeting
$\operatorname{supp}\eta$ we have
\begin{equation}\label{band:local}
 \int_{Q_1(0,3H_*)}|U|^q
 \le\tau\int_{Q_2(0,3H_*)}|U|^q
  +C_{H_*,\tau}S^{-q}\int_{Q_2(3,3H_*)}|\nabla U|^q .
\end{equation}

Otherwise translate $(x_i,\gamma_j(x_i))$ to zero and dilate by $S$.
Denote the rescaled cells by $\widetilde Q_s(a,b)$. Normalizing the
solutions gives a sequence $v_k$ solving~\eqref{eq:eig-loc}
with $K=\varepsilon_k\to0$ and zero trace on the bottom such that
\[
 \int_{\widetilde Q_2(0,3H_*)}|v_k|^q=1,\qquad
 \int_{\widetilde Q_1(0,3H_*)}|v_k|^q\ge\tau,\qquad
 \int_{\widetilde Q_2(3,3H_*)}|\nabla v_k|^q\to0.
\]
Pass to a uniform limit of the Lipschitz graphs on $[-2,2]$.
Lemma~\ref{lem:local}(1) and $q\ge p$ give local bounds up to the
bottom. By the remark after Lemma~\ref{lem:local}, a subsequence
converges in $C^1_{\loc}$ inside the limiting cell to a $p$-harmonic
function $v$. Since $\nabla v=0$ above height $3$, $v$ is constant
there. Apply Lemma~\ref{lem:intfactor} with $K=0$ after subtracting
this constant. Thus $v$ is constant throughout the cell.

The uniform decay in Lemma~\ref{lem:local}(2), applied on fixed
small disks at the bottom, forces the constant to be zero.
Together with interior convergence this gives
$\int_{\widetilde Q_1(0,4)}|v_k|^q\to0$.
Integrating vertically from heights in $(3,4)$ gives
\[
 \int_{\widetilde Q_1(4,3H_*)}|v_k|^q
 \le C_{H_*}\left(\int_{\widetilde Q_1(3,4)}|v_k|^q+
 \int_{\widetilde Q_1(3,3H_*)}|\nabla v_k|^q\right)\to0,
\]
contradicting the lower bound. This proves~\eqref{band:local}.

\emph{Summing the cells.} Fix a closed subannulus $\mathcal R'$
of $\mathcal R^\circ$ containing $\operatorname{supp}\nabla\eta$
in its interior. On $Q=Q_2(0,3H_*)$ the bounds
\[
 \sup_Q w_0\le C_{H_*}\inf_Q w_0,\qquad
 \sup_Q\eta^2\le2\eta^2+C_{H_*}S^{-2}\one_{\mathcal R'}
\]
follow from~\eqref{pair} along overlapping disks of radius $c/S$
above $Sr=1$, the constant vertical extension below it, and the
bounds on $\nabla T,\nabla\eta$. Multiply~\eqref{band:local} by
$S^{q+2}\sup_Q(\eta^2w_0)$ and sum. Bounded overlap and
$w_0|\nabla U|^q\le C|V|^2$ for $Sr>3$ give
\begin{align*}
 &(1-C_{H_*}\tau)S^{q+2}\int_{\{0<Sr<3H_*\}}\eta^2w_0|U|^q\\
 &\quad\le C_{H_*,\tau}S^2\int_{\{3<Sr<3H_*\}}\eta^2|V|^2
 +C_{H_*,\tau}\int_{\mathcal R'\cap D_j}(|V|^2+S^q w_0|U|^q).
\end{align*}
In the strip $S^2\le16H_*^2\beta/(r+H_*/S)^2$. Choose
$C_{H_*}\tau\le1/2$ and use~\eqref{signed:ann} and~\eqref{wall:weight}
on $\mathcal R'$ to obtain~\eqref{band}.

\emph{Step 2. Transport above the strip.}
For a standard mollifier $\varrho$ set
\[
 \eta_1=\eta\min\{1,(Sr/H_*-2)_+\},\qquad
 g(z)=(\varrho_{c N_0/S}*\mathcal C_0)(z+\ii N_0/S)
\]
with $g$ defined near $\operatorname{supp}\eta_1$ and extended smoothly.
For fixed $N_0$, small $c$ and large $j$, the averaging disks lie
in a fixed smaller band. By~\eqref{pair} along the vertical segment
and $\int\nabla\varrho=0$,
\[
 |g-\mathcal C_0|\le C_{H_*,N_0},\qquad
 |\nabla g|\le C_{H_*}S/N_0 .
\]
Recall that $\mathcal X=\nabla T/|\nabla T|^2$, so
$|\Div\mathcal X|\le C L_T/|\nabla T|$. On
$\operatorname{supp}\eta_1\subset\{Sr\ge2H_*\}$, \eqref{fluxcomp}
and $cS\le|\nabla T|\le CS$ give
\begin{align*}
 c_{H_*,N_0}w_0&\le e^{-q(T+g)}\le C_{H_*,N_0}w_0,\\
 \kappa+|\Div\mathcal X|+|\mathcal Xg|
 &\le C(\varepsilon^p+H_*^{-1})+C_{H_*}/N_0 .
\end{align*}

The height cutoff varies only for $2H_*<Sr<3H_*$, with gradient
bounded by $C_L S/H_*$. By~\eqref{signed:ann}, \eqref{wall:weight}
and~\eqref{band},
\[
 \int|\nabla\eta_1|^2(|V|^2+S^q w_0|U|^q)
 \le C_{H_*}I+CS^N A.
\]
By Lemma~\ref{lem:signed}, $\eta_1|V|$ belongs to
$W^{1,2}_0(\mathcal U\cap\{Sr>2H_*\})$, since it has zero trace
at $Sr=2H_*$ and vanishes near the other sides. Thus
Lemma~\ref{lem:pair}(iii) and~\eqref{I} yield
\begin{align*}
 \int_{\{\nabla U\ne0\}}\eta_1^2|V|^2|Z_T|^2
 &\le2I+C_{H_*}\int|\nabla(\eta_1|V|)|^2\le C_{H_*}(I+J_0)+CS^N A.
\end{align*}
On the support of $\eta_1$, $w_0|\nabla U|^q\le C|V|^2$ and
$L_T\le C/r\le C/(r+H_*/S)$. Hence Lemma~\ref{lem:transport}
applied to $\eta_1,g$ gives, once its smallness condition holds,
\begin{equation}\label{wall:transport}
 S^2\int_{B_{6r_0}\cap D_j}\eta_1^2w_0|D_U|^2
 \le C_{H_*,N_0}(I+J_0)+CS^N A .
\end{equation}

\emph{Step 3. Absorption.} Split~\eqref{rough} at $Sr=3H_*$,
using $|D_U|^2\le C(|\nabla U|^q+S^q|U|^q)$ on the overlap
$2H_*\le Sr<3H_*$. Then
\begin{align*}
 J_0&\le C\int_{\{Sr\ge2H_*\}}\frac{\eta^2|V|^2}{r^2}
 +C\varepsilon^{2p}S^2\left[\int\eta_1^2w_0|D_U|^2+\int_{\{1\le Sr<3H_*\}}
            \eta^2(|V|^2+S^qw_0|U|^q)\right]\\
 &\le (C/\beta)I+C_{H_*,N_0}\varepsilon^{2p}(I+J_0)+CS^N A
\end{align*}
by~\eqref{band} and~\eqref{wall:transport}. The first term uses
$r+H_*/S\le3r/2$ for $Sr\ge2H_*$. Since the coefficient of $J_0$
in~\eqref{I} is uniform,
\[
 I+J_0\le\left(C/\beta+C_{H_*,N_0}\varepsilon^{2p}\right)
          (I+J_0)+CS^N A .
\]
Fix $\beta$ with $C/\beta\le1/4$. With $\varepsilon(p)$ as in
Lemma~\ref{lem:transport}, choose $H_*$ for~\eqref{Dineq} with
$C/H_*\le\varepsilon(p)/4$, then $N_0$ with
$C_{H_*}/N_0\le\varepsilon(p)/4$. Since $\varepsilon=K/S\to0$,
\eqref{trans} holds and $C_{H_*,N_0}\varepsilon^{2p}\le1/4$
for large $j$. Hence $I+J_0\le CS^N A$.

\emph{Step 4. Recovering the mass.} Since $\eta_1=1$ on
$B_{r_0}\cap D_j\cap\{Sr\ge3H_*\}$, \eqref{eq:recover} gives
\[
 S^q\int_{B_{r_0}\cap D_j\cap\{Sr\ge3H_*\}}w_0|U|^q
 \le C\int\eta_1^2(|V|^2+w_0|D_U|^2)\le CS^N A
\]
by~\eqref{wall:transport} and the bound on $I$. Use~\eqref{band}
below this height and~\eqref{wall:weight} to recover~\eqref{wallmass}.
\end{proof}

\section{Logarithmic growth and nodal length}\label{sec:growth}

By the weighted estimates in Section~\ref{sec:weighted}, the logarithmic
limits are subharmonic (Proposition~\ref{prop:profiles}). We use this
to bound the average growth on terminal squares.

\subsection{Logarithmic limits}

Recall that $q=2\max\{1,p-1\}$. For $\dd\mu_j=|U_j|^q\dd X$,
we have
\[
 \frac{1}{qS_j}\log\int_E e^{qS_jf_j}\dd\mu_j
 =\frac{1}{S_j}\log
 \|e^{S_jf_j}U_j\|_{L^q(E)}.
\]
The following lemma is \cite[Lemma~2.1, p.~3]{SharpSurface}
with $S_j$ replaced by $qS_j/2$.

\begin{lemma}\label{lem:log}
Let $G\subset\R^2$ be open and let $\mu_j$ be nonnegative
Borel measures on $G$ with $\mu_j(G)\le1$.
Suppose that $S_j\to\infty$.
After passing to a subsequence, there exists an upper
semicontinuous function $V:G\to[-\infty,0]$ with the
following property.

If $f_j\in C(G;\R)$ converge locally uniformly to $f$, then
\begin{align*}
 \limsup_{j\to\infty}\frac{1}{qS_j}
 \log\int_F e^{qS_jf_j}\dd\mu_j
 &\le\sup_F(V+f)
 &&\text{for every compact }F\subset G,\\
 \liminf_{j\to\infty}\frac{1}{qS_j}
 \log\int_O e^{qS_jf_j}\dd\mu_j
 &\ge\sup_O(V+f)
 &&\text{for every open }O\subset G.
\end{align*}
Here $\log0=\sup\varnothing=-\infty$.
\end{lemma}

In the interior we subtract a linear function $\mathbf B_j\cdot X$
from $\log|U_j|$. We allow a subharmonic function to be identically
$-\infty$ on a connected component.

\begin{proposition}\label{prop:profiles}
Let $G\subset\R^2$ be open and let
$\gamma_j:\R\to\R$ be Lipschitz functions with
$\Lip\gamma_j\le L$ converging locally uniformly to $\gamma$.
Write
\[
 D_j=D_{\gamma_j}=\{(x,y)\in\R^2:y>\gamma_j(x)\}.
\]
Let $K_j\ge0$ and suppose that $U_j\in W^{1,p}_{\loc}(G)$ satisfies
\[
 -\Delta_p U_j=K_j^p|U_j|^{p-2}U_j
 \quad\text{weakly in }G\cap D_j,
 \qquad
 U_j=0\quad\text{a.e.\ in }G\setminus D_j.
\]
Let $\mathbf B_j\in\R^2$ and suppose that
\[
 S_j\to\infty,\qquad
 \frac{K_j}{S_j+|\mathbf B_j|}\to0.
\]
Let $V$ be any logarithmic limit given by
Lemma~\ref{lem:log} for the measures
\[
 \dd\mu_j=e^{-q\mathbf B_j\cdot X}|U_j|^q\dd X,
 \qquad \mu_j(G)\le1.
\]
Then the following hold.
\begin{enumerate}
\item[(i)]
$V$ is subharmonic in $G\cap D_\gamma$.

\item[(ii)]
If $\mathbf B_j=0$ for all $j$, let
$\Phi:\Hp\to D_\gamma$ be the normalized conformal map
of Lemma~\ref{lem:charts}. The even extension
\[
 V^e(x+\ii y):=V\bigl(\Phi(x+\ii|y|)\bigr)
\]
is subharmonic on
$\{x+\ii y\in\C:\Phi(x+\ii|y|)\in G\}$.
\end{enumerate}
\end{proposition}

\begin{proof}
Fix the subsequence defining $V$. By
\cite[Lemma~2.4, p.~6]{SharpSurface}, it suffices to exclude smooth
upper tests with nonzero gradient and negative Laplacian at a finite
contact point. All functions tested below are upper semicontinuous
and locally bounded above.

To pass to the limit in \eqref{intmass} and~\eqref{wallmass}, let
$B_{6r_0}\Subset G$ and set $\mathcal R=\overline B_{6r_0}\setminus B_{2r_0}$.
Let $P$ be continuous near $\overline B_{6r_0}$ and $\psi_j$ measurable
with $|\psi_j-P|\le\delta$ $\mu_j$-a.e.\ there. If
\[
 \int_{B_{r_0}}e^{-qS_j\psi_j}\dd\mu_j
 \le e^{o(S_j)}\int_{\mathcal R}e^{-qS_j\psi_j}\dd\mu_j,
\]
then
\[
 \sup_{B_{r_0}}(V-P)\le\max_{\mathcal R}(V-P)+2\delta.
\]
Replacing $\psi_j$ by $P$ adds a factor of at most $e^{2qS_j\delta}$.
Take logarithms, divide by $qS_j$ and apply Lemma~\ref{lem:log}
to the open disk and the compact annulus.

\smallskip
\noindent\emph{(i) Interior points.}
Suppose that a smooth function $P$ touches $V$ from above at
$X_0\in G\cap D_\gamma$ and $\Delta P(X_0)<0$. We claim that
\[
 \frac{\mathbf B_j}{S_j}\longrightarrow-\nabla P(X_0).
\]
Adding $|X-X_0|^4$ makes the contact strict without changing
the first two derivatives at $X_0$. If the claim fails, then along a
subsequence on a fixed disk $B_{7r_0}(X_0)\Subset G\cap D_\gamma$,
\[
 |\mathbf B_j/S_j+\nabla P|\ge c,\qquad -\Delta P\ge c.
\]
Set $T_j=\mathbf B_j\cdot X+S_jP$. Since $|\nabla T_j|\ge cS_j$
and $|\mathbf B_j|\le|\nabla T_j|+CS_j$, we have
\[
 c(S_j+|\mathbf B_j|)\le|\nabla T_j|\le C(S_j+|\mathbf B_j|),
 \qquad -\Delta T_j\ge cS_j,\qquad |D^2T_j|\le CS_j.
\]
For large $j$ the disk lies in $D_j$, and
$K_j/\inf_{B_{7r_0}}|\nabla T_j|\to0$.
Applying~\eqref{intmass} to $T_j$ gives
\[
 S_j\int_{B_{r_0}}e^{-qS_jP}\dd\mu_j
 \le C\int_{\mathcal R}e^{-qS_jP}\dd\mu_j .
\]
The comparison above with $\delta=0$ gives the contradiction
\[
 0=\sup_{B_{r_0}}(V-P)\le\max_{\mathcal R}(V-P)<0.
\]
On this fixed subsequence, all such tests have the same gradient
$\xi$ at their contact points. Subtracting $\xi\cdot X$ from $V$ and
the tests makes these gradients zero, so the criterion applies.
If there are no such tests, apply it directly to $V$.

\smallskip
\noindent\emph{(ii) Even reflection.}
Let $\mathbf B_j=0$ for all $j$. By (i) and conformal invariance,
$V^e$ is subharmonic off $\R$. If (ii) fails, the criterion gives
a smooth upper test $\zeta$ at $x_0\in\R$ with $\Delta\zeta(x_0)<0$.
Average $\zeta$ with its reflection and add $|z-x_0|^4$ to make
the test even in $y$ and the contact strict.

Choose $b\ne0$ so that on a small closed disk about $x_0$,
\[
 \zeta_{xx}<2b<-\zeta_{yy}.
\]
If $b<0$ and $\zeta_x(x_0)=0$, maximize
$V^e-\zeta-s(x-x_0)$ on this disk for small $s>0$.
Strict contact rules out the circle. Since $\Delta\zeta<0$, the
maximum principle rules out points off $\R$. At a maximizer $x_s\in\R$,
\[
 s(x_s-x_0)\le V^e(x_s)-\zeta(x_s)\le0,\qquad
 \zeta_x(x_s)+s\ge s>0
\]
since $\zeta_{xx}<0$. Replace $\zeta$ by $\zeta+s(x-x_0)$
plus the maximum and relabel $x_s$ as $x_0$.

\smallskip
\noindent\emph{Boundary phase.}
Put $a=\zeta_x(x_0)$. We now have $a\ne0$ or $b>0$. Set
\[
 \mathcal P_\delta(z)=\zeta(x_0)+(a+\ii\delta)(z-x_0)+b(z-x_0)^2,
 \qquad P=\Re\mathcal P_0.
\]
Since $\zeta_y(x_0)=\zeta_{xy}(x_0)=0$, our choice of $b$
gives $D^2(P-\zeta)(x_0)>0$.
Thus $P$ touches $V^e$ strictly from above at $x_0$.

For $\delta>0$, $\Im\mathcal P_\delta'=\delta+2by$ is positive
on the real axis, and throughout $\overline\Hp$ if $a=0$.
If $a\ne0$, continuity gives, on a small closed upper half-disk
about $x_0$ and for all small $\delta>0$,
\[
 |\arg\mathcal P_\delta'-\arg a|<\pi/2-\arctan L,
 \qquad \arg a\in\{0,\pi\}.
\]
Thus Proposition~\ref{prop:phase} applies on a fixed upper
half-disk $O$ of radius at most one for all small $\delta$.

\smallskip
\noindent\emph{Boundary comparison.}
Fix a smaller concentric upper half-disk $O'$ with
$\Phi(\overline{O'})\subset G$. Write $B_r=B_r(\Phi(x_0))$.
As in Section~\ref{sec:mass}, choose $r_0>0$ independently
of $\delta$ so that for all large $j$,
\[
 \overline B_{7r_0}\subset G,\qquad
 B_{7r_0}\cap D_j\subset\mathcal U_j\subset\Phi_j(O')\subset G.
\]
Each point of $G\setminus\overline{D_\gamma}$ has a neighborhood
eventually disjoint from $D_j$, so $V=-\infty$ there by
Lemma~\ref{lem:log}. Using the extension of $\Phi^{-1}$ from
Lemma~\ref{lem:charts} and shrinking $r_0$ if necessary, we get
\[
 \max_{\mathcal R}(V-P\circ\Phi^{-1})<0
 =\sup_{B_{r_0}}(V-P\circ\Phi^{-1}).
\]

Apply Proposition~\ref{prop:phase} to $\mathcal P_\delta$ with
$\varepsilon_j=K_j/S_j\to0$ and error $\delta$.

Since $\Re\mathcal P_\delta=P-\delta y$, \eqref{phasebounds}
and Lemma~\ref{lem:charts} give, for large $j$,
\[
 \|\psi_j-P\circ\Phi^{-1}\|_{L^\infty(B_{7r_0}\cap D_j)}
 \le 2\delta+
 \|P\circ\Phi_j^{-1}-P\circ\Phi^{-1}\|_{L^\infty(B_{7r_0})}
 \le3\delta .
\]
Since $U_j\in W^{1,p}_{\loc}(G)$ vanishes a.e.\ in $G\setminus D_j$,
its trace on $G\cap\partial D_j$ is zero. Thus~\eqref{wallmass} yields
\[
 \int_{B_{r_0}\cap D_j}e^{-qS_j\psi_j}\dd\mu_j
 \le C_\delta S_j^{N_\delta}
 \int_{\mathcal R\cap D_j}e^{-qS_j\psi_j}\dd\mu_j .
\]
Since $\mu_j(G\setminus D_j)=0$ and
$\log(C_\delta S_j^{N_\delta})=o(S_j)$, the comparison with
error $3\delta$ gives
\[
 0\le\max_{\mathcal R}(V-P\circ\Phi^{-1})+6\delta .
\]
Letting $\delta\downarrow0$ contradicts strict contact.
\end{proof}

\begin{corollary}\label{cor:root}
Let $\Omega\subset\R^2$ be a bounded connected Lipschitz domain
and let $O\subset\R^2$ be open with $O\cap\Omega\ne\varnothing$.
There exists $C=C(\Omega,p,O)>0$ such that every eigenpair
$(\lambda,u)$ of~\eqref{eq:eigen} satisfies
\[
 \int_{O\cap\Omega}|u|^q
 \ge e^{-C\lambda^{1/p}}\int_\Omega|u|^q.
\]
\end{corollary}

\begin{proof}
Otherwise choose eigenpairs $(\lambda_j,u_j)$ with $K_j=\lambda_j^{1/p}$ and
\[
 \int_\Omega|u_j|^q=1,\qquad
 \int_{O\cap\Omega}|u_j|^q<e^{-j^2K_j}.
\]
Set $S_j=jK_j\to\infty$, since $K_j\ge\lambda_{1,p}(\Omega)^{1/p}>0$.
Extend $u_j$ by zero. Applying Lemma~\ref{lem:log} to
$|u_j|^q\dd X$ on $\R^2$ gives
\[
 \max_{\overline\Omega}V=0,\qquad
 \sup_{O\cap\Omega}V\le\liminf_{j\to\infty}(-j/q)=-\infty.
\]

Apply Proposition~\ref{prop:profiles} locally with $\mathbf B_j=0$,
noting that $K_j/S_j=1/j$. Thus $V$ is subharmonic
in $\Omega$. Even reflection turns a boundary maximum into an
interior one. In either case the strong maximum principle and
connectedness give $V\equiv0$ in $\Omega$, a contradiction.
\end{proof}

\subsection{Subdivision and growth estimates near the boundary}

Let $L\ge1$ bound the Lipschitz constants of the boundary charts.
With $R_0,\tau$ from Proposition~\ref{prop:terminal}, set
$\varepsilon_0=\tau/20$ and choose
$R=R(p,L)\ge\max\{1000,20R_0+10\}$ large enough for Lemma~\ref{lem:near}.

For a square $Q$ of center $x_Q$ and side length $s_Q$
meeting $\overline\Omega$, set
\[
 K_Q=\lambda^{1/p}s_Q,\qquad
 E(Q)=\log\frac{\|u\|_{L^q(B_{Rs_Q}(x_Q)\cap\Omega)}}
                 {\|u\|_{L^q(B_{s_Q}(x_Q)\cap\Omega)}},
 \qquad N(Q)=\frac{E(Q)}{K_Q}.
\]
The denominator in $E(Q)$ is positive by Lemma~\ref{lem:intfactor}.

Choose a root square $P$ with $B_{10Rs_P}(x_P)$ contained
in $\Omega$ or in a single boundary chart, aligning the axes
in the latter case.
Fix an integer $A\ge2$ and put $\rho=1/A$.
A square $Q$ is \emph{terminal} if $K_Q\le\varepsilon_0$.
Otherwise, divide it into $A^2$ equal children and retain
those meeting $\overline\Omega$.

Call $Q$ \emph{near} if
$\dist(x_Q,\partial\Omega)\le(2R+2)s_Q$ and \emph{far} otherwise.

\smallskip
\noindent\emph{Terminal squares.}
Let $Q$ be terminal with $Q\cap Z_u\ne\varnothing$.
If $\dist(x_Q,\partial\Omega)\le10s_Q$, take $x_{\rm c}$
nearest to $x_Q$ on $\partial\Omega$ and $\ell=20s_Q$.
Otherwise take $x_{\rm c}\in Q\cap Z_u$ and $\ell=2s_Q$,
using radius $4$ in the interior case of
Proposition~\ref{prop:terminal}.

In both cases $\lambda^{1/p}\ell\le\tau$, $B_{s_Q}(x_Q)\subset B_\ell(x_{\rm c})$
and
\[
 B_{R_0\ell}(x_{\rm c})\subset B_{Rs_Q}(x_Q)
 \quad\text{or}\quad
 B_{4\ell}(x_{\rm c})\subset B_{10s_Q}(x_Q)\subset\Omega,
\]
respectively.
By H\"older's inequality,
\[
 \ell^{-2/q}\|u\|_{L^q(B_{s_Q}(x_Q)\cap\Omega)}
 \le C\|u\|_{L^\infty(B_\ell(x_{\rm c})\cap\Omega)}.
\]
Thus \eqref{terminal} after rescaling gives
\begin{equation}\label{eq:cost}
 \HH^1(Z_u\cap Q)\le Cs_Q(1+E(Q))
 =C\lambda^{1/p}|Q|(K_Q^{-1}+N(Q)).
\end{equation}
For a nonterminal root $P$, every terminal descendant
satisfies $K_Q>\rho\varepsilon_0$.
It therefore suffices to prove
\[
 \sum_{Q\in\T}|Q|N(Q)\le C|P|(1+N(P)),
\]
where $\T$ denotes the family of terminal descendants of $P$.

\smallskip
\noindent\emph{Growth on descendants.}
For a sequence of parents $P_j$, extend the corresponding
eigenfunctions $u_j$ by zero and normalize them so that
\[
 U_j(X)=u_j(x_{P_j}+s_{P_j}X),\qquad
 \int_{B_R}|U_j|^q\,\dd X=1,\qquad
 \int_{B_1}|U_j|^q\,\dd X=e^{-qE(P_j)}.
\]
Suppose $S_j\ge E(P_j)$, $S_j\to\infty$ and
$K_{P_j}/S_j\to0$.
Applying Lemma~\ref{lem:log} to $\dd\mu_j=|U_j|^q\dd X$
on $B_R$ gives, along a subsequence,
\[
 \max_{\overline B_1}V
 \ge\limsup_{j\to\infty}\frac{-E(P_j)}{S_j}\ge-1.
\]
For proper descendants $Q_j$ with fixed rescaled center $y$
and side length $r$, we have $\overline B_{Rr}(y)\subset B_R$ and
\[
 E(Q_j)=\frac1q\log
 \frac{\mu_j(B_{Rr}(y))}{\mu_j(B_r(y))}.
\]
Lemma~\ref{lem:log} on the closed outer disk and the open inner disk gives
\begin{equation}\label{growth:child}
 \limsup_{j\to\infty}\frac{E(Q_j)}{S_j}
 \le\max_{\overline B_{Rr}(y)}V-\sup_{B_r(y)}V
 =:G_{y,r}(V),
\end{equation}
provided that $\sup_{B_r(y)}V>-\infty$.

\begin{lemma}\label{lem:near}
Let $Q_i$ be the retained children in the $A\times A$
subdivision of a near nonterminal square $P$.
For all sufficiently large $A$, we have
\begin{align*}
 \rho^2\sum_i N(Q_i)
 &\le C(1+N(P)),\\
 \rho^2\sum_{Q_i\text{ near}}N(Q_i)
 &\le\tfrac14 N(P)+C,\\
 \rho^2\#\{i:Q_i\text{ near}\}
 &\le\tfrac14,
\end{align*}
where $\rho=1/A$ and $C=C(p,L,A)$.
\end{lemma}

\begin{proof}
After rescaling to unit side, the near children lie in a strip
of width $C_R\rho$ about the boundary graph. Thus
$\rho^2\#\{i:Q_i\text{ near}\}\le C_R\rho\le1/4$
for large $A$.

\emph{The reflected profile.}
By Lemma~\ref{lem:charts} and compactness of the graphs
meeting $\overline B_{10}$ with $\Lip\gamma\le L$,
choose $R_1=R_1(L)\ge1$ and then $R=R(p,L)$ so that,
with $\varphi=\Phi^{-1}$,
\[
 \varphi(\overline B_1)\subset B_{R_1},\qquad
 \Phi(\overline B_{9R_1})\subset B_R.
\]

If either of the first two estimates fails for fixed large $A$,
choose near parents $P_j$ violating it with $C=j^2$ and set
\[
 S_j=E(P_j)+jK_{P_j}=K_{P_j}(N(P_j)+j).
\]
Since $K_{P_j}>\varepsilon_0$, we have $S_j\to\infty$
and $K_{P_j}/S_j\to0$.
Pass to a logarithmic limit $V$ as above, keeping the
retained and near indices fixed.

If $\dist(x_{P_j},\partial\Omega)>10s_{P_j}$ along a subsequence,
take $R_1=1$, $\Phi=\varphi=\mathrm{id}$ and $V^e=V$ on $B_9$.
Otherwise pass to a locally uniform limit of the rescaled graphs
meeting $\overline B_{10}$. In this case $V=-\infty$ off
$\overline{D_\gamma}$. In either case Proposition~\ref{prop:profiles} gives
\[
 \Delta V^e\ge0\quad\text{in }B_{9R_1},\qquad
 V^e\le0,\qquad \max_{\overline B_{R_1}}V^e\ge-1.
\]
Apply the submean inequality on a disk of radius $7R_1$ centered
at a maximum point of $V^e$ on $\overline B_{R_1}$.
Testing against a cutoff then gives
\[
 \|V^e\|_{L^1(B_{6R_1})}+(\Delta V^e)(B_{5R_1})\le C.
\]
By the Riesz decomposition on $B_{5R_1}$, the harmonic interior
estimate and $|z|^{-1}\in L^t_{\loc}$,
\[
 \|\nabla V^e\|_{L^t(B_{4R_1})}\le C_t,\qquad 1<t<2.
\]

\emph{Growth on each child.}
For each retained center $y_i$, put
$d_i=2\diam\varphi(B_{R\rho}(y_i))$ and
$\mathcal B_i=B_{d_i}(\varphi(y_i))$.
Quasisymmetry gives
\[
 \varphi(\overline B_{R\rho}(y_i))\subset\tfrac12\mathcal B_i,
 \qquad
 \mathcal B_i\subset\varphi(B_{C_R\rho}(y_i))\cap B_{4R_1},
\]
hence bounded overlap for large $A$.

Each retained child meets the closed limiting domain within
$\rho/\sqrt2$ of $y_i$. Thus $\varphi(B_\rho(y_i))$ contains
a disk of radius $cd_i$, chosen in $\Hp$ in the boundary case.
Use the average of $V^e$ there to bound the inner supremum
from below and the submean inequality on disks of radius
$d_i/2$ to bound the outer maximum from above.
By Poincar\'e's inequality,
\[
 G_{y_i,\rho}(V)
 \le C\fint_{\mathcal B_i}
 \left|V^e-\fint_{\mathcal B_i}V^e\right|
 \le\frac C{d_i}\int_{\mathcal B_i}|\nabla V^e|.
\]

\emph{Summation.}
The local H\"older bound for the normalized extensions in the proof
of Lemma~\ref{lem:charts} gives $\rho\le Cd_i^{1/K_L}$.
Choose $1<t<2$ with $K_L(2/t-1)\le1/4$. Then
\[
 G_{y_i,\rho}(V)
 \le Cd_i^{1-2/t}\|\nabla V^e\|_{L^t(\mathcal B_i)}
 \le C\rho^{-1/4}\|\nabla V^e\|_{L^t(\mathcal B_i)}.
\]
For any index set $I$, since $K_{Q_{i,j}}=\rho K_{P_j}$,
\eqref{growth:child} and bounded overlap yield
\begin{align*}
 \limsup_{j\to\infty}
 \frac{\rho^2\sum_{i\in I}N(Q_{i,j})}{N(P_j)+j}
 &\le\rho\sum_{i\in I}G_{y_i,\rho}(V)\\
 &\le C\rho^{3/4}(\#I)^{1-1/t}
 \|\nabla V^e\|_{L^t(B_{4R_1})}\\
 &\le C\rho^{3/4}(\#I)^{1/2},
\end{align*}
with $C$ independent of $A$.

For all retained children this is at most $CA^{1/4}$,
and for near children at most $C\rho^{1/4}<1/4$.
These contradict the respective lower bounds
$j$ and $1/4$ for the quotient.
\end{proof}

\subsection{Interior subdivision}

Call a square $Q$ \emph{interior} if $B_{Rs_Q}(x_Q)\subset\Omega$.
A linear term in $\log|u|$ may contribute to $N(Q)$
at every scale. Following \cite[Sections~3--5]{SharpSurface},
we subtract a linear function from $\lambda^{-1/p}\log|u|$
on each interior square.

For an interior square $Q$ and $\mathbf b\in\R^2$, set
\[
 M(Q,\mathbf b)=\frac1{K_Q}
 \log\frac{\|e^{-\lambda^{1/p}\mathbf b\cdot x}u\|_{L^q(B_{Rs_Q}(x_Q))}}
           {\|e^{-\lambda^{1/p}\mathbf b\cdot x}u\|_{L^q(B_{s_Q}(x_Q))}}.
\]
Replacing $x$ by $x-x_Q$ in the weights gives
\[
 M(Q,0)=N(Q),\qquad
 |M(Q,\mathbf b)-N(Q)|\le(R+1)|\mathbf b|.
\]

\begin{lemma}\label{lem:update}
For all sufficiently large $A$, there exist constants
$C_{\rm sl}>1$ and $C>0$ depending only on $p,L,A$
with the following property.
Let $P$ be an interior parent with children $Q_i$
and let $\mathbf b\in\R^2$.
If
\[
 S\ge\max\{C_{\rm sl},K_PM(P,\mathbf b)\},\qquad
 S+K_P|\mathbf b|\ge C_{\rm sl}K_P,
\]
then there exist slopes $\mathbf b_i\in\R^2$ such that
\begin{equation}\label{update}
 \rho^2\sum_i M(Q_i,\mathbf b_i)\le\frac S{2K_P},\qquad
 \rho^2\sum_i|\mathbf b_i-\mathbf b|\le\frac{CS}{K_P}.
\end{equation}
\end{lemma}

\begin{proof}
Fix $A>10R$ sufficiently large and suppose otherwise.
Take counterexamples $P_j,\mathbf b_j,S_j$ with $C_{\rm sl}=C=j$.
In parent coordinates normalize $U_j$ so that
\[
 \dd\mu_j=e^{-qK_{P_j}\mathbf b_j\cdot X}|U_j|^q\dd X,\qquad
 \mu_j(B_R)=1,\quad \mu_j(B_1)\ge e^{-qS_j}.
\]
Since $S_j\ge j$ and $K_{P_j}/(S_j+K_{P_j}|\mathbf b_j|)\le1/j$,
Lemma~\ref{lem:log} and Proposition~\ref{prop:profiles} give a subharmonic
limit $V\le0$ on $B_R$ with $\max_{\overline B_1}V\ge-1$.

For the rescaled child centers $y_i$, the argument of
\cite[Lemmas~3.2--3.3]{SharpSurface} gives vectors
$\mathbf c_i$ satisfying
\[
 \rho^2\sum_i|\mathbf c_i|\le C_R,\qquad
 \rho\sum_iG_{y_i,\rho}(V-\mathbf c_i\cdot X)
 \le C_R\rho(1+|\log\rho|)<\frac14.
\]
The same argument applies for any fixed $R\ge1000$,
since the decomposition uses only $B_{11}$ and the
logarithmic kernel is split at $2R\rho$.

Set $\mathbf b_{i,j}=\mathbf b_j+S_j\mathbf c_i/K_{P_j}$. Then
\[
 \rho^2\sum_i|\mathbf b_{i,j}-\mathbf b_j|\le C_R S_j/K_{P_j}.
\]
Up to a constant, the additional weight on $\mu_j$ is
$e^{-qS_j\mathbf c_i\cdot X}$. Applying Lemma~\ref{lem:log} with
$f(X)=-\mathbf c_i\cdot X$ and using $K_{Q_{i,j}}=\rho K_{P_j}$ gives
\[
 \limsup_{j\to\infty}\frac{K_{P_j}}{S_j}
 \rho^2\sum_i M(Q_{i,j},\mathbf b_{i,j})
 \le\rho\sum_i G_{y_i,\rho}(V-\mathbf c_i\cdot X)<\tfrac14.
\]
Thus~\eqref{update} holds for large $j$, a contradiction.
\end{proof}

Fix $A=A(p,L)$ large enough for Lemmas~\ref{lem:near} and~\ref{lem:update}.
Every interior square $P$ generates a full tree. Starting at $Q_0=P$,
choose $Q_{i+1}$ uniformly among the $A^2$ children of $Q_i$ until
the first terminal square. Write
\[
 K_i=K_{Q_i}=\rho^i K_P,\quad N_i=N(Q_i),\quad
 T=\min\{i\ge0:K_i\le\varepsilon_0\}.
\]
Write $\mathbb P_Q,\mathbb E_Q$ for probability and expectation
starting at $Q$. Each terminal descendant $F$ of $Q$ is reached
with probability $|F|/|Q|$.

Set
\[
 L_0=2(R+1)C_{\rm sl},\qquad
 \theta=\min\bigl(\{0\le i\le T:N_i\le L_0\}\cup\{T\}\bigr).
\]
Fix any $\mathbf b_0\in\R^2$ and write
$M_i=M(Q_i,\mathbf b_i)$.
For $i<\theta$, assign slopes to all children of $Q_i$
by Lemma~\ref{lem:update} with $S=K_iM_i+C_{\rm sl}$,
and let $\mathbf b_{i+1}$ be the slope of the chosen child.
Indeed, since $N_i>L_0$,
\[
 S+K_i|\mathbf b_i|
 \ge\frac{K_iN_i}{R+1}
 >2C_{\rm sl}K_i.
\]

\begin{lemma}\label{lem:persist}
Suppose that $K_P>\rho\varepsilon_0$. Then
\[
 \mathbb E\left[
 \sum_{i=0}^{\theta}M_i+
 \sum_{i=0}^{\theta-1}|\mathbf b_{i+1}-\mathbf b_i|
 \right]\le C(1+M_0).
\]
Moreover, if $\mathbf b_0\ne0$, then
\[
 \mathbb P\{N_\theta\le L_0\}
 \le\frac{C(1+M_0)}{|\mathbf b_0|}.
\]
Here $C=C(p,L,A)$ is independent of $T$ and $\mathbf b_0$.
\end{lemma}

\begin{proof}
We follow \cite[Lemmas~4.2--4.3]{SharpSurface}.
By \eqref{update}, for some $c>0$ and $i<\theta$,
\[
 \mathbb E[M_{i+1}+c|\mathbf b_{i+1}-\mathbf b_i|\mid Q_i]
 \le\tfrac34 M_i+C/K_i.
\]
Summing up to $\theta$ gives
\[
 \mathbb E\left[M_\theta+\sum_{i<\theta}
 \left(\tfrac14 M_i+c|\mathbf b_{i+1}-\mathbf b_i|\right)\right]
 \le M_0+C\sum_{i<T}K_i^{-1}\le M_0+C,
\]
since $K_i=\rho^{i-T}K_T$ and $K_T>\rho\varepsilon_0$.

We claim that for every interior square $Q$ with $K_Q>\rho\varepsilon_0$,
\[
 N(Q)\le L_0\quad\Longrightarrow\quad
 |\mathbf b|\le C+M(Q,\mathbf b).
\]
Otherwise choose such $Q_j$ with $N(Q_j)\le L_0$,
$|\mathbf b_j|\to\infty$ and $M(Q_j,\mathbf b_j)<|\mathbf b_j|$.
In rescaled coordinates take the first axis along $\mathbf b_j$
and normalize $\int_{B_R}|U_j|^q=1$. For $S_j=K_{Q_j}|\mathbf b_j|$,
\[
 \frac{K_{Q_j}+E(Q_j)}{S_j}
 =\frac{1+N(Q_j)}{|\mathbf b_j|}\to0.
\]
Since $S_j\to\infty$, Lemma~\ref{lem:log} and
Proposition~\ref{prop:profiles} give a subharmonic unweighted
limit $V\le0$ with $\max_{\overline B_1}V=0$. Hence $V\equiv0$
in $B_R$. Applying Lemma~\ref{lem:log} with $f(X)=-X_1$ gives
\[
 \liminf_{j\to\infty}\frac{M(Q_j,\mathbf b_j)}{|\mathbf b_j|}
 \ge\sup_{B_R}(-X_1)-\max_{\overline B_1}(-X_1)
 =R-1>1,
\]
a contradiction.

Applying the claim at $Q_\theta$ yields
\[
 |\mathbf b_0|\mathbb P\{N_\theta\le L_0\}
 \le C+\mathbb E\left[M_\theta+
 \sum_{i<\theta}|\mathbf b_{i+1}-\mathbf b_i|\right]
 \le C(1+M_0).\qedhere
\]
\end{proof}
\begin{lemma}\label{lem:packing}
In a full interior tree with root $P$,
\[
 \mathbb E N_T\le C(1+N(P)),
\]
where $C$ is independent of $T$.
\end{lemma}
\begin{proof}
The case $T=0$ is immediate. Fix $H_0>L_0$ to be chosen below.
An excursion starts when $N_i>H_0$ and ends at the first
subsequent $N_i\le L_0$. Repeat this rule and let $\mathcal F$
denote the nonroot entry squares.

Since their parents satisfy $N\le H_0$, applying
\eqref{update} with zero slope and
$S=H_0K_{\rm parent}+C_{\rm sl}$ gives
\[
 \sup_{Q\in\mathcal F}N(Q)
 \le C_A(H_0+C_{\rm sl}/\varepsilon_0).
\]

\smallskip
\noindent\emph{Packing.}
We adapt the proof of \cite[Proposition~5.3]{SharpSurface}.
If no $H_0>L_0$ gives $\sum_{F\in\mathcal F}|F|\le C|P|$ uniformly,
then by \cite[Lemma~5.4]{SharpSurface}, for each integer $j>L_0$
there is a tree with $H_0=j$ and an entry $Q_j$ such that
\[
 \left|\left\{x\in20A Q_j:
 \sum_{\substack{F\in\mathcal F\\s_F<s_{Q_j}}}\one_F(x)\le j
 \right\}\right|<|Q_j|/j.
\]
Here $20A Q_j$ denotes the square concentric with $Q_j$ of side
length $20A s_{Q_j}$.
Thus more than $j$ levels remain. Rescale the parents $P_j$ with
$S_j=jK_{P_j}$. On a subsequence the rescaled child center $y$ is fixed.
Since $N(P_j)\le j<N(Q_j)$, Proposition~\ref{prop:profiles}
and \eqref{growth:child} give a subharmonic limit $V$ with
\[
 \max_{\overline B_1}V\ge-1,\qquad G_{y,\rho}(V)\ge\rho.
\]
Thus $V$ is nonconstant on $B_2$. As in Lemma~\ref{lem:near},
$V\in W^{1,1}_{\loc}(B_R)$. Choose a Lebesgue point
$X_*\in B_2$ of $\nabla V$ with value $\mathbf c\ne0$.
Let $z$ be the center of a square of side $r=A^{-\ell}$ in the
extended grid containing $X_*$. Since $|z-X_*|\le r/\sqrt2$,
the submean inequality on disks of radius $r$ and Poincar\'e's
inequality give, as in~\cite[(5.3)]{SharpSurface},
\[
 G_{z,r}(V-\mathbf c\cdot X)
 \le C_R r\fint_{B_{(R+2)r}(X_*)}|\nabla V-\mathbf c|
 =o(r)\qquad(\ell\to\infty).
\]
In the original coordinates this square $Q'_j$ lies in $20A Q_j$
and has area $A^{2-2\ell}|Q_j|$. For fixed $\ell$ and large $j$
it belongs to the tree, since otherwise its interior is disjoint from the root
and contradicts the area bound above.

By Lemmas~\ref{lem:persist} and~\ref{lem:log},
\begin{align*}
 \limsup_{j\to\infty}\mathbb P_{Q'_j}\{N_\theta\le L_0\}
 &\le\frac C{|\mathbf c|}\limsup_{j\to\infty}
       \frac{M(Q'_j,j\mathbf c)}j\\
 &\le\frac C{r|\mathbf c|}G_{z,r}(V-\mathbf c\cdot X).
\end{align*}
Fix $\ell$ so that the last bound is less than $1/2$.
On at least half of $Q'_j$ there is at most one entry from that
level on and at most $\ell$ earlier entries finer than $Q_j$.
For large $j$, $\ell+1\le j$ and $\tfrac12 A^{2-2\ell}>1/j$,
a contradiction. Hence $\sum_{F\in\mathcal F}|F|\le C|P|$.

\smallskip
\noindent\emph{Terminal contribution.}
For each $Q\in\mathcal F\cup\{P\}$, start with zero
slope at $Q$. Lemma~\ref{lem:persist} gives
\[
 \mathbb E_Q N_\theta
 \le\mathbb E_Q\left[M_\theta+(R+1)
 \sum_{i<\theta}|\mathbf b_{i+1}-\mathbf b_i|\right]
 \le C(1+N(Q)).
\]
Every path with $N_T>H_0$ has a final excursion lasting
to $T$. Hence, as in \cite[Theorem~3.3]{Goel},
\[
 \mathbb E N_T
 \le H_0+\frac1{|P|}
 \sum_{Q\in\mathcal F\cup\{P\}}|Q|\mathbb E_QN_\theta
 \le C(1+N(P)).\qedhere
\]
\end{proof}

\subsection{Proof of the nodal length bound}

\begin{proposition}\label{prop:tree}
For every root square $P$ in the above subdivision,
\[
 \HH^1(Z_u\cap P)
 \le C_{p,L}s_P\bigl(1+K_P+E(P)\bigr).
\]
\end{proposition}

\begin{proof}
The terminal case follows from \eqref{eq:cost}.
Every far square $Q$ is interior and has only far descendants,
since their centers lie within $s_Q$ of $x_Q$ and their side
lengths are at most $s_Q/2$.
For a near root, summing the last two estimates of
Lemma~\ref{lem:near} over near parents gives
\[
 \tfrac34\sum_{Q\text{ near}}|Q|\le |P|,\qquad
 \tfrac34\sum_{Q\text{ near}}|Q|N(Q)
 \le |P|N(P)+C\sum_{Q\text{ near}}|Q|,
\]
since every nonroot near square has a near parent.

For a far square $F$, Lemma~\ref{lem:packing} gives
\[
 \sum_{\substack{Q\in\T\\Q\subseteq F}}|Q|N(Q)
 =|F|\mathbb E_F N_T\le C|F|(1+N(F)).
\]
For a far root take $F=P$. Otherwise sum over the far children
of near parents and use Lemma~\ref{lem:near} and the two bounds above.
In either case
\[
 \sum_{Q\in\T}|Q|N(Q)\le C|P|(1+N(P)).
\]
Since $K_Q>\rho\varepsilon_0$ on $\T$, \eqref{eq:cost} yields
\[
 \HH^1(Z_u\cap P)\le C\lambda^{1/p}|P|(1+N(P))
 =Cs_P(K_P+E(P)).\qedhere
\]
\end{proof}

\begin{proof}[Proof of the upper bound in Theorem~\ref{thm:length}]
Cover $\overline\Omega$ by finitely many fixed root squares $P$.
By Corollary~\ref{cor:root},
\[
 E(P)\le\frac1q\log
 \frac{\int_\Omega|u|^q}
      {\int_{B_{s_P}(x_P)\cap\Omega}|u|^q}
 \le C(\Omega,p)\lambda^{1/p}.
\]
Summing the bounds in Proposition~\ref{prop:tree} and using
$\lambda^{1/p}\ge\lambda_{1,p}(\Omega)^{1/p}>0$, we obtain
\[
 \HH^1(Z_u)\le C(\Omega,p)\lambda^{1/p}.\qedhere
\]
\end{proof}

\section{Sharpness of the bounds}\label{sec:examples}\label{sec:sharpness}

Fix $1<p<\infty$. We prove sharpness for
Theorems~\ref{thm:length} and~\ref{thm:singular}.

Let $R=(0,a)\times(0,b)$, with $a,b>0$. Suppose that $\Omega$ is a
bounded connected Lipschitz domain whose closure is the union of $M$
closed cells of the grid $a\ZZ\times b\ZZ$. Let $B$ be the number of
cell sides on $\partial\Omega$ and $h$ the number of holes of $\Omega$.

\begin{proposition}\label{sharp:main}
For every integer $n\ge2$ there is a Dirichlet eigenpair $(\Lambda_n,u_n)$
of~\eqref{eq:eigen} on $\Omega$ with
\[
 \Lambda_n=n^p\lambda_{1,p}(R),\qquad \mathcal N(u_n)=Mn^2.
\]
Moreover,
\begin{equation}\label{sharp:counts}
\begin{aligned}
 \HH^1(Z_{u_n})
 &=Mn(a+b)-\tfrac12\HH^1(\partial\Omega),\\
 \#\Sigma_{u_n}
 &=\sum_{z\in\Sigma_{u_n}}d_z
 =Mn^2-\tfrac12 Bn+1-h.
\end{aligned}
\end{equation}
\end{proposition}

\begin{proof}
Subdivide each cell into $n^2$ copies of $R_n=n^{-1}R$. Let $w>0$ be
a first Dirichlet eigenfunction on $R$ and put $v(x)=w(nx)$ on $R_n$.
For each refined cell $C=(ia/n,jb/n)+R_n$, let $S_C$ reflect $R_n$
in its vertical midline if $i$ is odd and its horizontal midline if
$j$ is odd, then translate by $(ia/n,jb/n)$. Set
\[
 \sigma_C=(-1)^{i+j},\qquad u_n(S_Cx)=\sigma_C v(x).
\]
Extending by zero from each cell gives $u_n\in W^{1,p}_0(\Omega)$.
For $\varphi\in C_c^\infty(\Omega)$ the alternating sum
\[
 \Phi=\sum_C\sigma_C\,\varphi\circ S_C
\]
lies in $W^{1,p}_0(R_n)$ since adjacent traces cancel and exterior
traces vanish. Testing the rescaled equation with $\Phi$ gives
\[
 \int_\Omega |\nabla u_n|^{p-2}\nabla u_n\cdot\nabla\varphi
 =\int_{R_n}|\nabla v|^{p-2}\nabla v\cdot\nabla\Phi
 =\Lambda_n\int_\Omega |u_n|^{p-2}u_n\varphi .
\]

By positivity of $v$, the zero traces and interior continuity, the nodal domains are
precisely the $Mn^2$ open cells. Summing their perimeters counts each
interior edge twice and each boundary edge once, proving the length
formula. At each interior vertex both partial derivatives vanish.
By Section~\ref{sec:singular}, a singular zero has $2(d_z+1)\ge4$
incident arcs. There are two along an open edge and four at an
interior vertex. Thus the singular zeros are exactly the interior
vertices, all with $d_z=1$.

The refined grid has $Bn$ boundary edges and as many boundary vertices.
If $E$ and $V$ denote the numbers of edges and vertices in $\overline\Omega$, then
\[
 2E=4Mn^2+Bn,\qquad V-E+Mn^2=1-h .
\]
Thus Euler's formula yields $\#\Sigma_{u_n}=V-Bn$ as in~\eqref{sharp:counts}.
\end{proof}

For $\Omega=R=(0,1)^2$, we have $\HH^1(Z_{u_n})=2(n-1)$ and
$\#\Sigma_{u_n}=(n-1)^2$. In general,
\[
 \lim_{n\to\infty}\frac{\HH^1(Z_{u_n})}{\Lambda_n^{1/p}}
 =\frac{M(a+b)}{\lambda_{1,p}(R)^{1/p}},\qquad
 \lim_{n\to\infty}\frac{\#\Sigma_{u_n}}{\Lambda_n^{2/p}}
 =\frac{M}{\lambda_{1,p}(R)^{2/p}} .
\]
Thus the exponents $1/p$ and $2/p$ are sharp.
Since $\#\Sigma_{u_n}/\mathcal N(u_n)\to1$, the coefficient of $\mathcal N(u)$
in~\eqref{eq:singular-count} is optimal.

Finally, taking $\Omega=R=(0,n)^2$ in Proposition~\ref{sharp:main} gives
\[
 \Lambda_n=n^p\lambda_{1,p}((0,n)^2)=\lambda_{1,p}((0,1)^2),
 \qquad
 \frac{\#\Sigma_{u_n}}{|\Omega|}
 =\frac{(n-1)^2}{n^2}\longrightarrow1.
\]
Thus the linear dependence on $|\Omega|$ in Theorem~\ref{thm:singular}
is sharp even at a fixed eigenvalue.

\begin{proposition}\label{sharp:constant}
For each $1<p<\infty$,
\[
 \sup_{\Omega,\,(\lambda,u)}
 \frac{\#\Sigma_u}{|\Omega|\lambda^{2/p}}
 =\frac{1}{\pi\lambda_{1,p}(B_1)^{2/p}},
\]
where the supremum is over bounded connected Lipschitz domains
$\Omega\subset\R^2$ and Dirichlet eigenpairs of~\eqref{eq:eigen}.
\end{proposition}

\begin{proof}
The upper bound follows from Theorem~\ref{thm:singular}.
For $Q=(-1,1)^2$ and $0<\delta<1/4$, set
\[
 D_\delta=B_1\cup\{X\in Q:\dist(X,\partial Q)<\delta\}.
\]
The circle $\partial B_1$ meets the sides of $(1-\delta)Q$ transversely.
Thus $D_\delta$ is a connected Lipschitz domain with four holes, and
\[
 |D_\delta|\longrightarrow\pi\quad(\delta\downarrow0),\qquad
 \lambda_{1,p}(D_\delta)\le\lambda_{1,p}(B_1).
\]

Reflect $D_\delta$ across the sides of $Q$ to form an $n\times n$
array, and let $\Omega$ be the interior of the union of the closed
copies. The strips join across the grid lines, so $\Omega$
is a connected Lipschitz domain of area $n^2|D_\delta|$.

Extend a positive first eigenfunction on $D_\delta$ by odd reflection
to $u\in W^{1,p}_0(\Omega)$. As in Proposition~\ref{sharp:main}, the
alternating sum of the pullbacks of $\varphi\in C_c^\infty(\Omega)$
lies in $W^{1,p}_0(D_\delta)$. Traces cancel on shared sides
and vanish on $\partial\Omega$, including the boundaries of the holes.
Testing with this sum gives~\eqref{eq:eigen} with $\lambda=\lambda_{1,p}(D_\delta)$.

By the zero traces and interior $C^1$ regularity, $u$ vanishes on
the grid lines. Both partial derivatives therefore vanish at each
of the $(n-1)^2$ interior vertices. Hence
\[
 \frac{\#\Sigma_u}{|\Omega|\lambda^{2/p}}
 \ge\frac{(1-1/n)^2}{|D_\delta|\lambda_{1,p}(B_1)^{2/p}}.
\]
Let $n\to\infty$ and then $\delta\downarrow0$.
\end{proof}

Finally, testing the Rayleigh quotient on $B_1$ with $1-|X|$ gives
\[
 1\le\lambda_{1,p}(B_1)\le
 \frac{\pi}{2\pi\int_0^1(1-r)^p r\dd r}
 =\frac{(p+1)(p+2)}2.
\]
Thus $\lambda_{1,p}(B_1)^{1/p}\to1$ as $p\to\infty$, and
Proposition~\ref{sharp:constant} shows that $1/\pi$ is optimal
uniformly in $p$.


\begin{thebibliography}{99}
\addtolength{\itemsep}{0pt plus .7pt}
\bibitem{AM}
G. Alessandrini and R. Magnanini,
\href{https://www.numdam.org/item/ASNSP_1992_4_19_4_567_0/}{The index of isolated critical points and solutions of elliptic equations in the plane},
\emph{Ann. Scuola Norm. Sup. Pisa Cl. Sci.} (4) \textbf{19} (1992), 567--589.

\bibitem{Anane}
A. Anane,
Simplicit\'e et isolation de la premi\`ere valeur propre du \textit{p}-laplacien
avec poids, \emph{C. R. Acad. Sci. Paris S\'er. I Math.}
\textbf{305} (1987), 725--728.

\bibitem{ADS}
T.~V. Anoop, P. Dr\'abek and S. Sasi,
On the structure of the second eigenfunctions of the \textit{p}-Laplacian on a ball,
\emph{Proc. Amer. Math. Soc.} \textbf{144} (2016), 2503--2512.

\bibitem{ACF}
C.~A. Antonini, G. Ciraolo and A. Farina,
Interior regularity results for inhomogeneous anisotropic quasilinear
equations, \emph{Math. Ann.} \textbf{387} (2023), 1745--1776. \href{https://arxiv.org/abs/2112.09087}{arXiv:2112.09087}.

\bibitem{AIM}
K. Astala, T. Iwaniec and G. Martin,
\emph{Elliptic Partial Differential Equations and Quasiconformal
Mappings in the Plane}, Princeton Mathematical Series, vol.~48,
Princeton University Press, Princeton, NJ, 2009.

\bibitem{BG}
J. Br\"uning and D. Gromes,
\"Uber die L\"ange der Knotenlinien schwingender Membranen,
\emph{Math. Z.} \textbf{124} (1972), 79--82.

\bibitem{BY}
F. Ballesta-Yag\"ue,
Analytic extensions of $A_\infty$-weights on Lipschitz curves and
their use in weighted Hardy spaces,
\href{https://arxiv.org/abs/2505.15278v2}{arXiv:2505.15278v2}, 2025.

\bibitem{CZ}
Y. Cai and J. Zhuge,
The sharp estimate of nodal sets for Dirichlet Laplace eigenfunctions
in polytopes, \emph{Math. Res. Lett.}, to appear. \href{https://arxiv.org/abs/2403.00279}{arXiv:2403.00279}.

\bibitem{Cheng}
S.-Y. Cheng, Eigenfunctions and nodal sets,
\emph{Comment. Math. Helv.} \textbf{51} (1976), 43--55.

\bibitem{CFG}
M. Cuesta, D.~G. de Figueiredo and J.-P. Gossez,
A nodal domain property for the \textit{p}-Laplacian,
\emph{C. R. Acad. Sci. Paris S\'er. I Math.} \textbf{330} (2000), 669--673.



\bibitem{Dong}
R.-T. Dong, Nodal sets of eigenfunctions on Riemann surfaces,
\emph{J. Differential Geom.} \textbf{36} (1992), 493--506.

\bibitem{DF}
H. Donnelly and C. Fefferman,
Nodal sets of eigenfunctions on Riemannian manifolds,
\emph{Invent. Math.} \textbf{93} (1988), 161--183.

\bibitem{DFBoundary}
H. Donnelly and C. Fefferman,
Nodal sets of eigenfunctions: Riemannian manifolds with boundary,
in \emph{Analysis, et cetera}, Academic Press, Boston, MA, 1990, 251--262.

\bibitem{DFSurface}
H. Donnelly and C. Fefferman,
Nodal sets for eigenfunctions of the Laplacian on surfaces,
\emph{J. Amer. Math. Soc.} \textbf{3} (1990), 333--353.

\bibitem{DR}
P. Dr\'abek and S.~B. Robinson,
On the generalization of the Courant nodal domain theorem,
\emph{J. Differential Equations} \textbf{181} (2002), 58--71.

\bibitem{FMP}
N. Fusco, F. Maggi and A. Pratelli,
\href{https://www.numdam.org/article/ASNSP_2009_5_8_1_51_0.pdf}{Stability estimates for certain Faber--Krahn, isocapacitary and Cheeger inequalities},
\emph{Ann. Sc. Norm. Super. Pisa Cl. Sci.} (5) \textbf{8} (2009), 51--71.

\bibitem{GT}
D. Gilbarg and N.~S. Trudinger,
\emph{Elliptic Partial Differential Equations of Second Order},
reprint of the 1998 edition, Classics in Mathematics,
Springer-Verlag, Berlin, 2001.

\bibitem{Goel}
D. Goel,
\href{https://hexagonmath.org/pdf/2612.03673v1}{Yau's nodal conjecture holds on smooth surfaces with boundary},
preprint, December 17, 2026.

\bibitem{Goering}
M. Goering, A Harnack inequality for weak solutions of the Finsler
$\gamma$-Laplacian, \href{https://arxiv.org/abs/2008.08028v2}{arXiv:2008.08028v2}, 2022.

\bibitem{Hara}
T. Hara, Strong barriers for weighted quasilinear equations,
\emph{Ann. Fenn. Math.} \textbf{49} (2024), 529--545.

\bibitem{HHL}
Q. Han, R. Hardt and F.-H. Lin,
Geometric measure of singular sets of elliptic equations,
\emph{Comm. Pure Appl. Math.} \textbf{51} (1998), 1425--1443.

\bibitem{HS}
R. Hardt and L. Simon, Nodal sets for solutions of elliptic equations,
\emph{J. Differential Geom.} \textbf{30} (1989), 505--522.

\bibitem{KL}
B. Kawohl and P. Lindqvist,
Positive eigenfunctions for the \textit{p}-Laplace operator revisited,
\emph{Analysis (Munich)} \textbf{26} (2006), 545--550.

\bibitem{KM}
T. Kuusi and G. Mingione,
A nonlinear Stein theorem, \emph{Calc. Var. Partial Differential Equations}
\textbf{51} (2014), 45--86.

\bibitem{LL}
E. Lindgren and P. Lindqvist, Regularity of the \textit{p}-Poisson
equation in the plane, \emph{J. Anal. Math.} \textbf{132} (2017), 217--228. \href{https://arxiv.org/abs/1311.6795v2}{arXiv:1311.6795v2}.

\bibitem{LogUpper}
A. Logunov,
Nodal sets of Laplace eigenfunctions: polynomial upper estimates of
the Hausdorff measure, \emph{Ann. of Math.} (2) \textbf{187} (2018),
221--239.

\bibitem{LogLower}
A. Logunov,
Nodal sets of Laplace eigenfunctions: proof of Nadirashvili's conjecture
and of the lower bound in Yau's conjecture,
\emph{Ann. of Math.} (2) \textbf{187} (2018), 241--262.

\bibitem{LM}
A. Logunov and E. Malinnikova,
Nodal sets of Laplace eigenfunctions: estimates of the Hausdorff
measure in dimensions two and three, in \emph{50 Years with Hardy Spaces},
Oper. Theory Adv. Appl., vol.~261, Birkh\"auser, Cham, 2018, 333--344.

\bibitem{LMNN}
A. Logunov, E. Malinnikova, N. Nadirashvili and F. Nazarov,
The sharp upper bound for the area of the nodal sets of Dirichlet
Laplace eigenfunctions, \emph{Geom. Funct. Anal.} \textbf{31}
(2021), 1219--1244.

\bibitem{MercuriI}
C. Mercuri,
Unique continuation, nonexistence and bubbling for the critical
\textit{p}-Laplace equation in the plane,
arXiv:2609.34204.

\bibitem{MercuriII}
C. Mercuri,
Unique continuation, nonexistence and bubbling for the critical
\textit{p}-Laplace equation II: the degenerate elliptic case and higher dimensions,
arXiv:2611.06694.

\bibitem{NV}
A. Naber and D. Valtorta,
Volume estimates on the critical sets of solutions to elliptic PDEs,
\emph{Comm. Pure Appl. Math.} \textbf{70} (2017), 1835--1897.

\bibitem{SharpSurface}
OpenAI,
\href{https://mathcommunity.github.io/oai-math-revised/papers/Sharp-nodal-length-on-smooth-surfaces-September-23-2026/paper.pdf}{Sharp nodal length on smooth surfaces},
preprint, September 23, 2026.

\bibitem{SmoothCounterexamples}
OpenAI,
\href{https://hub.valency.io/works/W_u8xg5pwy}{Smooth counterexamples to Yau's nodal upper bound in dimensions three and four},
preprint, September 23, 2026.

\bibitem{Poliquin}
G. Poliquin,
Bounds on the principal frequency of the \textit{p}-Laplacian,
in \emph{Geometric and Spectral Analysis}, Contemp. Math., vol.~630,
Amer. Math. Soc., Providence, RI, 2014, 349--366. \href{https://arxiv.org/abs/1304.5131}{arXiv:1304.5131}.

\bibitem{Prause}
I. Prause,
On a H\"older constant in the theory of quasiconformal mappings,
\emph{Comput. Methods Funct. Theory} \textbf{14} (2014), 483--486.


\bibitem{Yau}
S.-T. Yau, Problem section,
in \emph{Seminar on Differential Geometry}, Ann. of Math. Stud.,
vol.~102, Princeton University Press, Princeton, NJ, 1982, 669--706.

\bibitem{ZhuPlane}
J. Zhu, Upper bound of critical sets of solutions of elliptic equations
in the plane, \emph{Vietnam J. Math.} \textbf{51} (2023), 799--810.

\bibitem{ZZ}
J. Zhu and J. Zhuge,
Nodal sets of Dirichlet eigenfunctions in quasiconvex Lipschitz domains,
\emph{Adv. Math.} \textbf{502} (2026), 111150.

\end{thebibliography}
\end{document}